\documentclass[11pt,a4paper]{article}
\usepackage[T1]{fontenc}
\usepackage{lmodern,amsmath,amssymb,amsthm,mathtools,microtype}
\usepackage[margin=28mm]{geometry}
\usepackage{needspace}
\usepackage[hidelinks]{hyperref}
\allowdisplaybreaks[1]
\hypersetup{pdfauthor={Gabriel Fernandes and Renan Maneli Mezabarba},pdftitle={The existence of Michael spaces is independent of ZFC}}
\newtheorem{thm}{Theorem}[section]
\newtheorem{prop}[thm]{Proposition}
\newtheorem{lem}[thm]{Lemma}
\newtheorem{cor}[thm]{Corollary}
\theoremstyle{definition}
\newtheorem*{definition}{Definition}
\newtheorem{claim}{Claim}
\newcommand{\Mon}{\mathrm{Mon}}
\newcommand{\slow}{\mathsf{G}}
\newcommand{\PP}{\mathbb Q_0}
\newcommand{\bb}{\mathfrak b}
\newcommand{\dd}{\mathfrak d}
\newcommand{\cc}{\mathfrak c}
\newcommand{\ls}{\leq^*}
\newcommand{\res}{\upharpoonright}
\newcommand{\cat}{\mathbin{{}^\frown}}

\newcommand{\QQ}{\mathbb Q_1}
\newcommand{\id}{\mathrm{id}}

\title{The existence of Michael spaces is independent of ZFC}
\author{Gabriel Fernandes\thanks{Institute of Mathematics and Computer Sciences, University of São Paulo, São Carlos, SP 13566-590, Brazil. \href{mailto:fernandes@icmc.usp.br}{\texttt{fernandes@icmc.usp.br}}. Supported in part by the São Paulo Research Foundation (FAPESP), grant~2025/09425-1.}
\and Renan Maneli Mezabarba\thanks{Department of Exact Sciences, State University of Santa Cruz, Ilhéus, BA, Brazil. \href{mailto:rmmezabarba@uesc.br}{\texttt{rmmezabarba@uesc.br}}}}\date{21 December 2026}
\begin{document}
\maketitle
\insert\footins{\footnotesize\raggedright
\par}
\vspace{-1.5em}

\begin{abstract}
We prove that the existence of a Michael space is independent of
$\mathsf{ZFC}$, settling Michael's problem. Starting from $\mathsf{CH}$,
we construct a cardinal-preserving forcing extension in which
$\bb=\dd=\cc=\aleph_2$ and the product of any Lindelöf space with
the irrationals is Lindelöf. In particular, the irrationals are
productively Lindelöf but not Menger. We use a countable support
iteration of two proper forcings with the Laver property. From a putative counterexample we extract a sequence of reals
and consider an initial segment in an intermediate model. The
choice of forcing depends on whether one real in that model bounds
each term of this initial segment on infinitely many prescribed
finite intervals.
\end{abstract}

\section{Michael's problem and the proof of the main theorem}\label{model}

We identify the irrationals with the Baire space $\omega^\omega$,
equipped with the product topology of discrete copies of $\omega$.
A \emph{Michael space} is a Lindelöf space $X$ for which
$X\times\omega^\omega$ is not Lindelöf. Michael's problem asks whether
$\mathsf{ZFC}$ proves the existence of a regular Michael space
\cite[p.~190, Problem~329]{Rudin}. Under $\mathsf{CH}$, Michael
constructed a hereditarily paracompact Lindelöf space whose product
with the irrationals is not even normal \cite[Example~3.2]{Michael71}.
We prove the following.

\begin{thm}\label{headline}
Assume $\mathsf{CH}$. There is a cardinal-preserving forcing which forces
$\bb=\dd=\cc=\aleph_2$ together with the following assertion.
\[
 (\forall X)\quad X\text{ is Lindelöf}
      \ \Longrightarrow\ X\times \omega^\omega\text{ is Lindelöf}.
\]
\end{thm}

Thus, assuming the consistency of $\mathsf{ZFC}$, the existence
of a Michael space is independent of $\mathsf{ZFC}$ even when
no separation axioms are required. Here
$\bb$ and $\dd$ are the bounding and dominating numbers for eventual
domination $\ls$ on $\omega^\omega$, and $\cc=2^{\aleph_0}$.

\paragraph{Idea of the proof.}
Suppose that $X$ is Lindelöf and that $X\times\omega^\omega$
has an open cover with no countable subcover. Along a $\ls$-increasing dominating sequence
$(d_i:i<\omega_2)$ we form increasing open sets $U_i$ by taking
unions of members of the cover. Each $U_i$ contains
$X\times\{z\in\omega^\omega:z\ls d_i\}$ but does not contain
$X\times\{z\in\omega^\omega:z\ls x\}$ for some nondecreasing
$x$. Let $\mu_i$ be the least ordinal $\mu$ for which
some such $x$ satisfies
\[
 \sup\{n\in\omega:(\forall k\in[n,d_i(n)])\ x(k)\le d_\mu(k)\}=\omega.
\]
Choose a corresponding $x_i$. At some stage $\delta$ of cofinality $\omega_1$
of our countable support iteration, the two sequences
$(x_i:i<\delta)$ and $(d_i:i<\delta)$ already belong to the intermediate
model. In that model we ask whether there is a single
$\mu<\delta$ for which the displayed equality holds for every
$i<\delta$ with $x=x_i$. The answer determines which of the two
forcings we choose at stage $\delta$.

If there is such a $\mu$, we use $\PP$. It adds a compact set $T_{d_\mu}$
such that each of its points is bounded by a real in the intermediate
model. Since $(d_i:i<\delta)$ dominates the reals of that model,
a Lindelöf argument gives $j<\delta$ with
\[
 X\times\{z\in\omega^\omega:(\exists t\in T_{d_\mu})\ z\ls t\}
 \subseteq U_j.
\]
Yet $x_i\ls t$ for some $j\le i<\delta$ and $t\in T_{d_\mu}$,
contradicting the choice of $x_i$.

Otherwise we use $\QQ$. It adds a compact set $K$ such that each
$x_i$, $i<\delta$, is eventually dominated by some point of $K$.
A Lindelöf argument then gives a single $y\in K$ with
$X\times\{z\in\omega^\omega:z\ls y\}\not\subseteq U_i$ for every
$i<\delta$. For this $y$ there is a real $a$ in the intermediate model
such that, for each $i<\delta$, infinitely many $n$ satisfy
$(\forall k\in[n,d_i(n)])\ y(k)\le a(k)$. Choose $\mu<\delta$ with $a\ls d_\mu$.
By the minimality of $\mu_i$, the witness $y$ gives
$\mu_i\le\mu$ for every $i<\delta$. Since $d_{\mu_i}\ls d_\mu$,
the displayed equality holds with $x=x_i$ for every $i<\delta$,
contrary to the assumption of this case.

The definitions of the compact sets are interpreted in the final
extension, so they may include points added by further forcing.
The Laver property of the tail of the iteration ensures that
the required bounds also hold for these points.
Sections~\ref{first} and~\ref{secondposet} give the two forcing
constructions. Section~\ref{conseq} discusses Michael sequences,
the consequences for selection principles and a problem left open
by Miller.

\subsection{Earlier results}
In the proof of \cite[Example~3.2(d)]{Michael71}, Michael traces the
existence assertion under $\mathsf{CH}$ to \cite[footnote~4]{Michael}.
He asks how far his examples depend on $\mathsf{CH}$ in
\cite[Question~7.1]{Michael71}.

The example in \cite[Example~3.2]{Michael71} is an uncountable
Lindelöf subspace of the Michael line containing the rationals.
Such a subspace exists
exactly when $\bb=\aleph_1$
\cite[Theorem~10.2 and Remark~10.5]{vanDouwen}. The criterion for
the existence of a concentrated Michael space is recorded in
\cite[p.~190]{Rudin} with reference to \cite{Lawrence}. A Michael
space under Martin's axiom is constructed in \cite{Alster}.
Theorem~2.2 of \cite{Moore} gives the existence of a
Michael space when $\dd=\operatorname{cov}(\mathcal M)$, where
$\operatorname{cov}(\mathcal M)$ is the covering number of the
meager ideal. Theorem~3.2 of \cite{Moore} gives a model with a
Michael space in which $\operatorname{cov}(\mathcal M)<\bb<\dd$.

Moore \cite[footnote~1]{Moore} records that Lawrence withdrew his
claim that $\bb=\dd$ implies the existence of a Michael space.
Martínez-Celis \cite[Theorem~1.2 and the consequence of Theorem~2.7]{MartinezCelis}
obtained a Michael space from a selective ultrafilter and
$\max\{\bb,\mathfrak g\}=\dd$, where $\mathfrak g$ is the groupwise
density number. This applies in particular if $\bb=\dd$ and there
is a selective ultrafilter. In the Laver model there are no rapid
ultrafilters \cite[Theorem~5]{Miller}, hence no selective ultrafilters.
The question of Michael spaces in that model was discussed by
Stepr\=ans \cite{Steprans}. A recent preprint
\cite[Theorem~1.1]{Jones} reports a positive answer. Our proof that
$\bb=\dd$ does not suffice uses no result from that preprint.

We adapt Moore's open cover argument \cite[Theorem~1.2 and the
remark following its proof]{Moore}. Working directly with the cover
lets us choose the witnesses $x_i$ to satisfy the interval condition
above. Corollary~\ref{cor:miller-compact} shows that $\PP$ adds
a compact set with the properties of Miller's example over any
ground model, a case left open in \cite[after Theorem~1]{MillerCompact}.

\subsection{Notation and preservation}
Write $\id(n)=n$ for the identity on $\omega$. For $x,y\in\omega^\omega$ put
\[
\begin{aligned}
 x\le y &\iff (\forall n<\omega)\ x(n)\le y(n),\\
 x\ls y &\iff (\exists m<\omega)(\forall n\ge m)\ x(n)\le y(n),\\
 \Mon &=\{x\in\omega^\omega:(\forall n<\omega)\ x(n)\le x(n+1)\}.
\end{aligned}
\]
For a ground model or a forcing extension $W$, write $\Mon^W$
for the set of nondecreasing functions in $(\omega^\omega)^W$.
Equip $\omega+1$ with the order topology. Its natural numbers are
isolated, and $[m,\omega]$, $m<\omega$, form a clopen neighborhood
base at $\omega$. The relation $\le$ is closed in $(\omega+1)^2$,
since its complement is
$\bigcup_{j<\omega}((j,\omega]\times[0,j])$.
We also use $\le$ coordinatewise on $(\omega+1)^\omega$.
Put
\[
 L=\{x\in(\omega+1)^\omega:(\forall n<\omega)\ x(n)\le x(n+1)\},
 \qquad D=L\setminus\Mon .
\]
Then $L$ is compact metrizable with a clopen base. Identify each
finite nondecreasing sequence $t$ of natural numbers with the
element of $D$ given by
\[
 x(n)=
 \begin{cases}
  t(n),&n<|t|,\\
  \omega,&n\ge |t|.
 \end{cases}
\]
Conversely, every element of $D$ has this form, using its restriction
to the least coordinate at which it takes the value $\omega$.
Thus $D$ is countable.

For $n,m<\omega$ write $[n,m]=\{k\in\omega:n\le k\le m\}$.

\begin{definition}
For $x,a,q\in\omega^\omega$ put
\[
 \slow(x,a,q)\iff
 \sup\{n\in\omega:(\forall k\in[n,q(n)])\ x(k)\le a(k)\}=\omega.
\]
\end{definition}
If $a\ls b$ and $\id\le q\ls q'$, then $\slow(x,a,q')$ implies
$\slow(x,b,q)$. Indeed, take $N<\omega$ such that
$n\le q(n)\le q'(n)$ and $a(n)\le b(n)$ for every $n\ge N$.
For each $n\ge N$ satisfying $(\forall k\in[n,q'(n)])\ x(k)\le a(k)$,
we have $[n,q(n)]\subseteq[n,q'(n)]$ and
$(\forall k\in[n,q(n)])\ x(k)\le a(k)\le b(k)$.
There are infinitely many such $n$.

We use $p'\le p$ to mean that $p'$ is stronger than $p$.
A family $\mathcal A$ is \emph{predense below} $p$ if every
$p'\le p$ is compatible with some $q\in\mathcal A$.

\begin{definition}
For a countable $M\prec H(\theta)$ with $\mathbb Q\in M$, a
condition $q\in\mathbb Q$ is \emph{$(M,\mathbb Q)$-generic} if
$\mathcal D\cap M$ is predense below $q$ whenever
$\mathcal D\subseteq\mathbb Q$ is dense and $\mathcal D\in M$.
The forcing $\mathbb Q$
is \emph{proper} if, for every sufficiently large regular $\theta$,
every such $M$ and every $p\in M\cap\mathbb Q$, there is an
$(M,\mathbb Q)$-generic $q\le p$.
\end{definition}

\begin{definition}
A forcing $\mathbb Q$ has the \emph{Laver property} if for every
sequence $(E_n)_{n<\omega}\in V$ of nonempty finite sets and every
function $w:\omega\to\omega\setminus\{0\}$ with $w\in V$ and
$w(n)\to\infty$, the following holds.

If $p\in\mathbb Q$ and $\dot v$ is a $\mathbb Q$-name such that
$p\Vdash_{\mathbb Q}\dot v\in\prod_{n<\omega}E_n$,
then there are a condition $p'\le p$ and a sequence
$(S_n)_{n<\omega}\in V$ such that
$S_n\subseteq E_n$, $|S_n|\le w(n)$ $(n<\omega)$,
and
$p'\Vdash_{\mathbb Q}(\forall n<\omega)\ \dot v(n)\in S_n$.
The product in the forcing statement is computed in the generic
extension.
\end{definition}

In the bounded-function formulation one takes
$E_n=\{0,\ldots,b(n)-1\}$ for a ground-model bound $b$.
Goldstern uses widths $2^n$ for $n>0$. For the equivalence with
arbitrary widths tending to infinity, see
\cite[Definitions~6.24--6.25 and Fact~6.26(1)--(2)]{Goldstern}.
One can decide the value at $n=0$ by strengthening the condition.
For arbitrary $E_n$, fix bijections $\iota_n:E_n\to\{0,\ldots,|E_n|-1\}$
in $V$. Apply the bounded-function formulation to $\iota_n(\dot v(n))$
and pull the resulting sets back by $\iota_n$.

Equivalently, given $(E_n)_n$ and $w$ in $V$ as
above, for each $v\in\prod_n E_n$ in the generic extension there
is a sequence $(S_n)_n\in V$ with $v(n)\in S_n\subseteq E_n$ and
$|S_n|\le w(n)$ for every $n$. To recover the definition,
strengthen the condition to decide this ground-model witness.
The converse follows by density.

\begin{lem}\label{laver-width}
It suffices to verify the Laver property for $w(n)=(n+1)^2$.
\end{lem}
\begin{proof}
Assume the property holds with widths $(n+1)^2$.
Fix $(E_n)_n,w\in V$ with each $E_n$ nonempty and finite,
$w(n)\ge1$, $w(n)\to\infty$, and let $p\Vdash\dot v\in\prod_n E_n$.
For each $j<\omega$ put
\[
 I_j=\{n<\omega:(j+1)^2\le w(n)<(j+2)^2\},
 \qquad F_j=\prod_{n\in I_j}E_n .
\]
The sets $I_j$ partition $\omega$ (allowing empty parts), and each
is finite since $w(n)\to\infty$. Thus $(F_j)_j\in V$ is a sequence
of nonempty finite sets, where $F_j=\{\emptyset\}$ if $I_j=\emptyset$.
The finite products are unchanged by forcing. Choose a name
$\dot t$ with $p\Vdash\dot t\in\prod_j F_j$ and
$p\Vdash(\forall j<\omega)\ \dot t(j)=\dot v\res I_j$.
By hypothesis there are $p'\le p$ and $(T_j)_j\in V$ such that
\[
 T_j\subseteq F_j,\qquad |T_j|\le(j+1)^2,\qquad
 p'\Vdash\dot t(j)\in T_j\quad(j<\omega).
\]
For each $n$ let $j$ be the unique index with $n\in I_j$ and
put $S_n=\{x(n):x\in T_j\}$. Then $(S_n)_n\in V$ and
\[
 S_n\subseteq E_n,\qquad |S_n|\le |T_j|\le(j+1)^2\le w(n),
 \qquad p'\Vdash\dot v(n)\in S_n .
\]
This proves the Laver property for arbitrary $w$.
\end{proof}

\subsection{The two compact sets}
The ground model $V$ in the next two theorems will later be an
intermediate model of the iteration. Fix a bijection
$\iota:\omega\to2^{<\omega}\setminus\{\emptyset\}$ in $V$ and identify
a function $p:2^{<\omega}\setminus\{\emptyset\}\to\omega$ with
the real $p\circ \iota$. Each such $p$ defines a map
$F_p:2^\omega\to\omega^\omega$ by
\[
 F_p(u)(n)=2\max\{n,p(u\res(n+1))\}+u(n).
\]
The map is continuous since each coordinate depends only on
$u\res(n+1)$. The congruence $F_p(u)(n)\equiv u(n)\pmod 2$ shows
that $F_p$ is injective, and $F_p(u)(n)\ge 2n\ge n$.
In any further extension $W$ we evaluate $F_p$ on $(2^\omega)^W$.

The conditions of $\PP$ are certain nonempty closed subsets of
the space of functions $p:2^{<\omega}\setminus\{\emptyset\}\to\omega$
with the product topology. The additional requirement on such
sets is given in Section~\ref{first}.
For a generic filter $\mathcal G$ define
\[
 p_{\mathcal G}(s)=m\iff
 (\exists P\in\mathcal G)\,(\forall p\in P)\ p(s)=m.
\]
We verify on page~\pageref{first-generic} that this defines a function.
Write $F=F_{p_{\mathcal G}}$ and $T=F[2^\omega]$.

\begin{thm}\label{main}
In $\mathsf{ZFC}$ there is a proper forcing $\PP$ of size at most
$\cc$ with the Laver property such that, whenever $\mathcal G$ is
$\PP$-generic over $V$, the function $p_{\mathcal G}$ belongs to
$V[\mathcal G]\setminus V$. In the extension put
$F=F_{p_{\mathcal G}}$ and $T=F[2^\omega]$. Then $T$ is compact
and the following hold.
\begin{enumerate}
\item Suppose $Z\subseteq\Mon$, $Z\in V$, and
\begin{equation}\label{gaps}
 V\models(\forall q\in\omega^\omega,\ q\ge\id)(\exists z\in Z)\ \slow(z,\id,q).
\end{equation}
Then in $V[\mathcal G]$ there are $z\in Z$ and $y\in T$ such that $z\ls y$.
\item In $V[\mathcal G]$ and in every further extension by a forcing
with the Laver property, interpret $T=F[2^\omega]$ using all
points of $2^\omega$ in that extension. Then
\[
             (\forall y\in T)(\exists h\in\omega^\omega\cap V)\quad y\le h.
\]
\end{enumerate}
\end{thm}

\begin{prop}[Change of variables]\label{prop:change-of-variables}
Let $\mathcal G$ be $\PP$-generic over $V$, where $\PP$ is the
forcing in Theorem~\ref{main}, and let $T$ be the compact set
given by that theorem. Let $a\in\Mon^V$ with $a\ge\id$.
In $V[\mathcal G]$ and in every further forcing extension, put
$T_a=\{a\circ y:y\in T\} =\{a\circ F_{p_{\mathcal G}}(u):u\in2^\omega\}$,
with $2^\omega$ evaluated in the corresponding extension.
Then $T_a$ is compact and the following hold.
\begin{enumerate}
\item Suppose $Z\subseteq\Mon$, $Z\in V$, and
$V\models(\forall q\in\omega^\omega,\ q\ge\id)(\exists z\in Z)\ \slow(z,a,q)$.
Then in $V[\mathcal G]$ there are $z\in Z$ and $t\in T_a$ such that
$z\ls t$.
\item In $V[\mathcal G]$ and after any further forcing with the
Laver property,
\[
 (\forall t\in T_a)(\exists h\in\omega^\omega\cap V)\quad t\le h.
\]
\end{enumerate}
\end{prop}
\begin{proof}
For each $m<\omega$ put
$\lambda_a(m)=\min\{k\in\omega:m\le a(k)\}$.
The minimum exists since $a(m)\ge m$. Thus
$\lambda_a:\omega\to\omega$, $\lambda_a\in V$.
As $a$ is nondecreasing, so is $\lambda_a$, and
$(\forall m,k<\omega)\ \lambda_a(m)\le k\iff m\le a(k)$.
Consequently, for all $z,q,y\in\omega^\omega$,
\begin{equation}\label{normal}
 \slow(z,a,q)\iff \slow(\lambda_a\circ z,\id,q),\qquad
 \lambda_a\circ z\ls y\iff z\ls a\circ y .
\end{equation}
Indeed, for each $k<\omega$, $z(k)\le a(k)$ is equivalent to
$(\lambda_a\circ z)(k)\le k$. Also,
$(\lambda_a\circ z)(k)\le y(k)$ if and only if $z(k)\le a(y(k))$.
The map $y\mapsto a\circ y$ is continuous, so $T_a$ is compact.

For (1), the set $\{\lambda_a\circ z:z\in Z\}\subseteq\Mon$
belongs to $V$ and satisfies \eqref{gaps} by the first equivalence
in \eqref{normal}. Apply Theorem~\ref{main}(1) to find $z\in Z$
and $y\in T$ with $\lambda_a\circ z\ls y$. The second equivalence
gives $z\ls a\circ y$.

For (2), fix $t=a\circ y\in T_a$. By Theorem~\ref{main}(2), there
is $h\in\omega^\omega\cap V$ with $y\le h$. Since $a$ is nondecreasing,
$t(n)=a(y(n))\le a(h(n))$ for every $n$, and $a\circ h\in V$.
\end{proof}

The second forcing uses finite nonempty subsets $e$ of $D$.
Each determines a clopen set
$U_e=\{y\in L:(\exists t\in e)\ y\le t\}$.
The second forcing adds a sequence $(e_i)_{i<\omega}$ of such
finite sets. In each extension interpret
$K=\bigcap_{i<\omega}U_{e_i}$ in the $L$ of that extension.

\begin{thm}\label{second}
In $\mathsf{ZFC}$ there is a proper forcing $\QQ$ of size at most
$\cc$ with the Laver property adding a new sequence $(e_i)_{i<\omega}$
of finite nonempty subsets of $D$ (identified with a real by
enumerating these subsets in $V$). Let $W$ be the $\QQ$-extension
or any further extension by a forcing with the Laver property.
In $W$ put $K=\bigcap_{i<\omega}U_{e_i}$. Then $K$ is a compact
subset of $\Mon^W$ and
\begin{align}
 &(\forall g\in\omega^\omega\cap V)(\exists y\in K)\quad g\ls y,
       \label{dominates}\\
 &(\forall y\in K)(\exists a\in\Mon\cap V,\ a\ge\id)
  (\forall q\in\omega^\omega\cap V,\ q\ge\id)\quad \slow(y,a,q).
       \label{slow}
\end{align}
\end{thm}

\subsection{Covers and the disjoint sum}
Part (2) of the next lemma adapts the argument for essential covers
in \cite[pp.~546--547]{Alster}.

\begin{lem}\label{cover}
Let $X$ be Lindelöf.
\begin{enumerate}
\item If $C\subseteq\omega^\omega$ is compact, then
$X\times\{z\in\omega^\omega:(\exists y\in C)\ z\ls y\}$
is Lindelöf.
\item If $\bb>\aleph_1$, every open cover of
$X\times\omega^\omega$ of size at most $\aleph_1$ has a countable
subcover.
\item Let $C\subseteq\omega^\omega$ be compact and let
$(U_i:i<\delta)$ be an increasing family of open subsets of
$X\times\omega^\omega$, where $\operatorname{cf}(\delta)>\omega$.
If
$X\times\{z\in\omega^\omega:(\exists y\in C)\ z\ls y\}
\subseteq\bigcup_{i<\delta}U_i$, then there is $j<\delta$ such that
$X\times\{z\in\omega^\omega:(\exists y\in C)\ z\ls y\}\subseteq U_j$.
\end{enumerate}
\end{lem}
\begin{proof}
For (1), the assertion is immediate if $C=\emptyset$. Suppose
$C\ne\emptyset$. For $s\in\omega^{<\omega}$, put
\[
 C_s=\{z\in\omega^\omega:s\subseteq z,          (\exists y\in C)(\forall k\ge |s|)\ z(k)\le y(k)\}.
\]
The set $C_s$ is closed, being the projection of a closed subset
of $\omega^\omega\times C$ along the compact factor $C$. Moreover,
\[
 C_s\subseteq\prod_{k<\omega}E_k,\qquad
 E_k=\begin{cases}
  \{s(k)\},&k<|s|,\\
  \{0,\ldots,\max_{y\in C}y(k)\},&k\ge |s|.
 \end{cases}
\]
Each $E_k$ is finite by compactness of $C$, so $C_s$ is compact.
Since the product of a Lindelöf space and a compact space is Lindelöf,
\[
 X\times\{z\in\omega^\omega:(\exists y\in C)\ z\ls y\}
 =\bigcup_{s\in\omega^{<\omega}}(X\times C_s)
\]
is Lindelöf as a countable union of Lindelöf subspaces.

For (2), suppose $(V_\alpha:\alpha<\omega_1)$ is an open cover of
$X\times\omega^\omega$ with no countable subcover. Choose
$(u_\alpha,z_\alpha)\notin\bigcup_{\xi<\alpha}V_\xi$ for each
$\alpha$. If $\bb>\aleph_1$, choose $h$ with $z_\alpha\ls h$
for every $\alpha$. By (1) applied to $C=\{h\}$,
the space
$X\times\{z\in\omega^\omega:z\ls h\}$
is Lindelöf. Thus a countable subfamily of $(V_\alpha:\alpha<\omega_1)$
covers this space. Choose $\beta<\omega_1$ strictly above the indices
of that subfamily. Since $z_\beta\ls h$, we have
$(u_\beta,z_\beta)\in\bigcup_{\xi<\beta}V_\xi$,
contrary to the choice of $(u_\beta,z_\beta)$.

For (3), by (1) there is a countable $I\subseteq\delta$ with
\[
 X\times\{z\in\omega^\omega:(\exists y\in C)\ z\ls y\}
 \subseteq\bigcup_{i\in I}U_i .
\]
Since $\operatorname{cf}(\delta)>\omega$, we have
$j=\sup I<\delta$ and $\bigcup_{i\in I}U_i\subseteq U_j$.
\end{proof}

\begin{definition}
Let $\PP$ and $\QQ$ be nonempty forcing notions.
Their \emph{disjoint sum} (or lottery sum, \cite[Section~3]{Hamkins}) is the partial order
$\PP\oplus\QQ =\{\mathbf 1\}\cup(\{0\}\times\PP) \cup(\{1\}\times\QQ)$,
where $\mathbf 1$ is a new greatest element. For $j\in\{0,1\}$
and $r,q\in\mathbb Q_j$, $(j,r)\le(j,q)$ if and only if
$r\le_{\mathbb Q_j}q$. Conditions from distinct copies are incompatible.
\end{definition}

\begin{lem}\label{sum-forcing}
For nonempty forcing notions $\PP,\QQ$, their sum has cardinality
$1+|\PP|+|\QQ|$. If both are proper, their sum is proper.
If both have the Laver property, their sum has the Laver property.
If both add a real, their sum adds a real.

For every $(\PP\oplus\QQ)$-generic filter $H$ over $V$, there is
a unique $j\in\{0,1\}$ such that
$H\cap(\{j\}\times\mathbb Q_j)\ne\emptyset$. The filter
$H_j=\{r\in\mathbb Q_j:(j,r)\in H\}$ is $\mathbb Q_j$-generic
over $V$ and satisfies $V[H]=V[H_j]$.
\end{lem}
\begin{proof}
By definition the sum has cardinality $1+|\PP|+|\QQ|$.
The set $(\{0\}\times\PP)\cup(\{1\}\times\QQ)$ is dense in
the sum. A generic filter $H$ meets exactly one of the two copies.
Projecting $H\cap(\{j\}\times\mathbb Q_j)$ onto the second
coordinate gives $H_j$. For every dense $\mathcal D\subseteq\mathbb Q_j$
in $V$, the union of $\{j\}\times\mathcal D$ and the other copy is dense
in the sum. Thus $H_j$ is generic over $V$. Conversely $H=\{\mathbf 1\}\cup(\{j\}\times H_j)$.
This proves the assertion about extensions and hence about new reals.
For each $(j,r)$, the map $t\mapsto(j,t)$ is an order isomorphism
from the cone below $r$ in $\mathbb Q_j$ onto the cone below $(j,r)$.
Every condition in the sum has a strengthening of the form $(j,r)$. Thus a name for a choice
from a sequence of finite sets, below $(j,r)$, corresponds to a
$\mathbb Q_j$-name below $r$. Applying the Laver property there and
using the isomorphism proves the Laver property for the sum.

For properness, let $\mathbb Q=\PP\oplus\QQ$, let
$M\prec H(\theta)$ be countable with $\mathbb Q\in M$, and take
$p\in M\cap\mathbb Q$. Each summand is definable from $\mathbb Q$
and $j\in\{0,1\}$, so belongs to $M$. By elementarity choose
$(j,p_j)\in M$ below $p$, and by properness choose an
$(M,\mathbb Q_j)$-generic $q_j\le p_j$.
If $\mathcal D\subseteq\mathbb Q$ is dense and $\mathcal D\in M$, then
$\mathcal D_j=\{r\in\mathbb Q_j:(j,r)\in\mathcal D\}$ is dense in
$\mathbb Q_j$ and belongs to $M$. For any $(j,r)\le(j,q_j)$,
some $t\in\mathcal D_j\cap M$ is compatible with $r$. Hence
$(j,t)\in\mathcal D\cap M$ is compatible with $(j,r)$.
This proves $(M,\mathbb Q)$-genericity of $(j,q_j)$.
\end{proof}

\subsection{The iteration and the choice of a summand}\label{sec:iteration}

\begin{proof}[Proof of Theorem~\ref{headline}]
Assume $V\models\mathsf{CH}$. Put
$E_{\omega_1}^{\omega_2^V}=\{\alpha<\omega_2^V:\operatorname{cf}^V(\alpha)=\omega_1\}$.
Let $(\mathbb P_\alpha,\dot{\mathbb A}_\alpha:\alpha<\omega_2^V)$
be the countable support iteration defined as follows.
For any $\mathbb P_{\omega_2^V}$-generic filter $G_{\omega_2^V}$
over $V$ and each $\alpha\le\omega_2^V$, put
$G_\alpha=G_{\omega_2^V}\cap\mathbb P_\alpha$,
$R_\alpha=(\omega^\omega)^{V[G_\alpha]}$.
Under the canonical embeddings, $G_\alpha$ is $\mathbb P_\alpha$-generic
over $V$ and $G_\alpha=G_\beta\cap\mathbb P_\alpha$ whenever
$\alpha\le\beta\le\omega_2^V$. For each $\alpha<\omega_2^V$,
the iterand $\mathbb A_\alpha=\dot{\mathbb A}_\alpha[G_\alpha]$
is defined in $V[G_\alpha]$ by
\[
 \mathbb A_\alpha=
 \begin{cases}
    \PP\oplus\QQ,&\alpha\in E_{\omega_1}^{\omega_2^V},\\
    \QQ,&\alpha\notin E_{\omega_1}^{\omega_2^V}.
 \end{cases}
\]
For each $\alpha<\omega_2^V$, in $V[G_\alpha]$, Theorems~\ref{main}
and~\ref{second} and Lemma~\ref{sum-forcing} give that $\mathbb A_\alpha$
is proper, has the Laver property and adds a real. Moreover, in
$V[G_\alpha]$,
\[
 2^{\aleph_0}\ge |\mathbb A_\alpha|=
 \begin{cases}
  1+|\PP|+|\QQ|,&\alpha\in E_{\omega_1}^{\omega_2^V},\\
  |\QQ|,&\alpha\notin E_{\omega_1}^{\omega_2^V}.
 \end{cases}
\]

By \cite[Lemma~1.8]{GJS}, applied in $V$ using $\mathsf{CH}$,
$\mathbb P_\gamma$ is proper and $\aleph_2$-cc for every
$\gamma\le\omega_2^V$, $V[G_\gamma]\models\mathsf{CH}$ for
$\gamma<\omega_2^V$, and $V[G_{\omega_2^V}]\models\cc\le\aleph_2$.
Thus $\omega_1$ is preserved by properness and cardinals at least
$\omega_2^V$ by the chain condition. Every $\delta\in E_{\omega_1}^{\omega_2^V}$
still has cofinality $\omega_1$. Indeed, fix a strictly increasing
cofinal map $h:\omega_1\to\delta$, $h\in V$. If $f:\omega\to\delta$
were cofinal in $V[G_{\omega_2^V}]$, then the function
$n\longmapsto\min\{\xi<\omega_1:f(n)\le h(\xi)\}$ would be cofinal
in $\omega_1$, contradicting preservation of $\omega_1$.
For $\gamma\in E_{\omega_1}^{\omega_2^V}\cup\{\omega_2^V\}$,
\cite[Fact~1.7]{GJS} gives
\begin{equation}\label{reals}
                 R_\gamma=\bigcup_{\xi<\gamma}R_\xi .
\end{equation}

For each $\xi<\omega_2^V$, the quotient
$\mathbb P_{\omega_2^V}/G_{\xi+1}$ is forcing equivalent in
$V[G_{\xi+1}]$ to the countable support iteration of the
remaining forcings, with stages $\eta$ satisfying
$\xi+1\le\eta<\omega_2^V$
\cite[Facts~4.4--4.5 and the proof of Theorem~4.6]{Goldstern}.
All the iterands of this iteration are proper and have the Laver
property in their respective models. By
\cite[Corollary~6.33]{Goldstern} and the equivalence with the
finite-set formulation proved before Lemma~\ref{laver-width},
the quotient $\mathbb P_{\omega_2^V}/G_{\xi+1}$ has the Laver
property in $V[G_{\xi+1}]$.

\smallskip\noindent\emph{The dominating sequence.}
For each $i<\omega_2^V$, we have $\mathbb A_{i+1}=\QQ$.
Let $K_{i+1}\subseteq\Mon^{V[G_{i+2}]}$ be the compact set added
by this forcing over $V[G_{i+1}]$ as in Theorem~\ref{second}.
Define in $V[G_{i+2}]$
$d_i(n)=\max\bigl(\{n\}\cup\{y(n):y\in K_{i+1}\}\bigr)$
$(n<\omega)$. Compactness of $K_{i+1}$ makes this maximum finite.
Since every $y\in K_{i+1}$ is nondecreasing, we have
$n\le d_i(n)\le d_i(n+1)$ $(n<\omega)$.
Thus $d_i\in\Mon^{V[G_{i+2}]}$ and $d_i\ge\id$.
By the maximum principle, fix in $V$ a sequence
$(\dot d_i:i<\omega_2^V)$, where each $\dot d_i$ is a
$\mathbb P_{i+2}$-name for the function defined by this formula.
In particular, $d_i=\dot d_i[G_{i+2}]$.

Given $g\in R_{i+1}$, \eqref{dominates} of Theorem~\ref{second}
gives $y\in K_{i+1}$ with $g\ls y\le d_i$, so $g\ls d_i$.
For $i<j$ we have $d_i\in R_{i+2}\subseteq R_{j+1}$, so
$d_i+1\ls d_j$ by applying the same argument to $d_i+1$.
For each $\gamma\in E_{\omega_1}^{\omega_2^V}\cup\{\omega_2^V\}$,
the sequence $(d_i:i<\gamma)$ belongs to $V[G_\gamma]$:
$(\dot d_i:i<\gamma)\in V$, and for every $i<\gamma$ we have
$i+2<\gamma$ and $d_i=\dot d_i[G_{i+2}]$ with
$G_{i+2}=G_\gamma\cap\mathbb P_{i+2}$.
Moreover, every tail of $(d_i:i<\gamma)$ dominates $R_\gamma$.
Indeed, fix $g\in R_\gamma$ and $j<\gamma$. By \eqref{reals},
choose $\xi<\gamma$ with $g\in R_\xi$. Then
$i=\max\{j,\xi\}$ satisfies $j\le i<\gamma$ and $g\in R_{i+1}$,
so $g\ls d_i$.

In $V[G_{\omega_2^V}]$, let $A\subseteq R_{\omega_2^V}$ with
$|A|<\omega_2^V$. For each $g\in A$, choose $\xi_g<\omega_2^V$
with $g\in R_{\xi_g}$. By regularity of $\omega_2^V$,
$\xi=\sup\{\xi_g:g\in A\}<\omega_2^V$ and $A\subseteq R_\xi$.
Thus $(\forall g\in A)\ g\ls d_\xi$, and consequently
\[
 \omega_2^V\le\bb\le\dd\le\cc\le\omega_2^V.
\]

\smallskip\noindent\emph{Witnesses from an open cover.}
Suppose, towards a contradiction, that there are a condition
$p\in\mathbb P_{\omega_2^V}$ and a $\mathbb P_{\omega_2^V}$-name
$\dot X$ such that
\[
 p\Vdash_{\mathbb P_{\omega_2^V}}\dot X\text{ is a Michael space}.
\]
Thus $p$ forces that $\dot X$ is Lindelöf and that there is an
open cover of $\dot X\times\omega^\omega$ with no countable subcover.
By the maximum principle, fix a $\mathbb P_{\omega_2^V}$-name
$\dot{\mathcal U}$ such that $p$ forces that $\dot{\mathcal U}$ is such
an open cover. Work in an arbitrary extension $V[G_{\omega_2^V}]$
with $p\in G_{\omega_2^V}$, and put
$X=\dot X[G_{\omega_2^V}]$, $\mathcal U=\dot{\mathcal U}[G_{\omega_2^V}]$.

For each $j<\omega_2^V$ choose $W_j$ to be the union of a countable
subfamily of $\mathcal U$ covering
$X\times\{z\in\omega^\omega:z\ls d_j\}$, using
Lemma~\ref{cover}(1) with $C=\{d_j\}$.
Put $U_i=\bigcup_{j\le i}W_j$ for $i<\omega_2^V$.
The family $(U_i:i<\omega_2^V)$ is increasing,
$X\times\{z\in\omega^\omega:z\ls d_i\}\subseteq U_i$ for every
$i$, and $U_i$ is a union of at most $|i+1|\cdot\aleph_0\le\aleph_1$
members of $\mathcal U$. If some $U_i=X\times\omega^\omega$,
then, since $\bb>\aleph_1$, Lemma~\ref{cover}(2) would give a
countable subcover of $\mathcal U$, a contradiction.

\begin{claim}\label{claim:least-witness}
For each $i<\omega_2^V$, there is a least ordinal $\mu_i<\omega_2^V$
for which there is $x_i\in\Mon$ satisfying
\begin{equation}\label{eq:least}
 \begin{gathered}
 X\times\{z\in\omega^\omega:z\ls x_i\}\not\subseteq U_i,\\
 \sup\{n\in\omega:(\forall k\in[n,d_i(n)])\ x_i(k)\le d_{\mu_i}(k)\}
 =\omega.
 \end{gathered}
\end{equation}
\end{claim}
\begin{proof}
Choose $(u,z)\notin U_i$ in the product and put
$x(n)=\max_{k\le n}z(k)$. Then $x\in\Mon$ and $z\le x$, so
$X\times\{v\in\omega^\omega:v\ls x\}\not\subseteq U_i$.
Since $(d_\mu:\mu<\omega_2^V)$ is dominating, choose $\mu$
with $x\ls d_\mu$. For all sufficiently large $n$ and every
$k\in[n,d_i(n)]$, we have $x(k)\le d_\mu(k)$.
Thus $\mu$ satisfies the requirement, and we may choose
the least such ordinal $\mu_i$.
\end{proof}

For each $i$, fix $\mu_i$ and a corresponding $x_i$. The following
equivalence will allow us to use only the sequences of reals when
choosing the forcing at stage $\delta$.

\begin{claim}\label{claim:minimum-implication}
For all $i,\mu<\omega_2^V$, the inequality $\mu_i\le\mu$
is equivalent to
\begin{equation}\label{min}
 \slow(x_i,d_\mu,d_i).
\end{equation}
Moreover, if $y\in\Mon$ satisfies
$X\times\{z\in\omega^\omega:z\ls y\}\not\subseteq U_i$ and
$\slow(y,d_\mu,d_i)$,
then $\mu_i\le\mu$ and \eqref{min} holds.
\end{claim}
\begin{proof}
If such a $y$ exists, then $\mu_i\le\mu$ by minimality. In
particular, if \eqref{min} holds, we may take $y=x_i$.
Conversely, suppose $\mu_i\le\mu$. Choose $N<\omega$ with
$d_{\mu_i}(k)\le d_\mu(k)$ for every $k\ge N$. By \eqref{eq:least},
for infinitely many $n\ge N$ and every $k\in[n,d_i(n)]$,
\[
 x_i(k)\le d_{\mu_i}(k)\le d_\mu(k).
\]
This gives \eqref{min}.
\end{proof}

By the maximum principle applied to the preceding construction in
the extensions containing $p$, fix in $V$ sequences of
$\mathbb P_{\omega_2^V}$-names
$(\dot U_i:i<\omega_2^V)$, $(\dot\mu_i:i<\omega_2^V)$ and
$(\dot x_i:i<\omega_2^V)$ such that whenever $p\in G_{\omega_2^V}$, the interpretations
$U_i=\dot U_i[G_{\omega_2^V}]$, $\mu_i=\dot\mu_i[G_{\omega_2^V}]$
and $x_i=\dot x_i[G_{\omega_2^V}]$ $(i<\omega_2^V)$
satisfy the properties established above for the $U_i$ and the
conclusions of Claims~\ref{claim:least-witness} and~\ref{claim:minimum-implication}.

\smallskip\noindent\emph{Reflecting the witnesses.}
By \eqref{min}, the statement $\sup\{\mu_i:i<\delta\}<\delta$
is determined by the sequences $(x_i:i<\delta)$ and $(d_i:i<\delta)$.
We choose $\delta$ of cofinality $\omega_1$ so that both sequences
have $\mathbb P_\delta$-names.

In $V$, for every $i<\omega_2^V$ and $n<\omega$, choose a
maximal antichain $A_{i,n}\subseteq\mathbb P_{\omega_2^V}$ below $p$
such that each $r\in A_{i,n}$ decides $\dot x_i(n)$. Since
$\mathbb P_{\omega_2^V}$ is $\aleph_2$-cc and the supports are countable,
\[
 \left|\bigcup_{n<\omega}\bigcup_{r\in A_{i,n}}
                     \operatorname{supp}(r)\right|
 \le\aleph_0\cdot\aleph_1\cdot\aleph_0=\aleph_1.
\]
For each $i<\omega_2^V$, choose $\rho(i)<\omega_2^V$ such that
$\bigcup_{n<\omega}\bigcup_{r\in A_{i,n}}\operatorname{supp}(r)\subseteq\rho(i)$.
Construct a strictly increasing sequence $(\alpha_\xi:\xi<\omega_1)$
of ordinals below $\omega_2^V$. Choose $\alpha_0$ such that
$\operatorname{supp}(p)\subseteq\alpha_0$, choose
$\alpha_{\xi+1}>\max\{\alpha_\xi,\sup\rho[\alpha_\xi]\}$ at
successor stages, and put $\alpha_\lambda=\sup_{\xi<\lambda}\alpha_\xi$
at nonzero limit stages $\lambda<\omega_1$. Regularity of
$\omega_2^V$ ensures that the sequence can be constructed and that
$\delta=\sup_{\xi<\omega_1}\alpha_\xi$ is less than $\omega_2^V$.
Then $\delta\in E_{\omega_1}^{\omega_2^V}$. For each $i<\delta$,
choose $\xi<\omega_1$ with $i<\alpha_\xi$. Then
$\rho(i)<\alpha_{\xi+1}<\delta$. Identifying $\mathbb P_\delta$
with the conditions supported in $\delta$ via the canonical embedding,
we have $p\in\mathbb P_\delta$ and $A_{i,n}\subseteq\mathbb P_\delta$
for $i<\delta$ and $n<\omega$.
The antichains are still maximal below $p$ in $\mathbb P_\delta$:
if $q\in\mathbb P_\delta$, $q\le p$, choose $r\in A_{i,n}$
and $s\in\mathbb P_{\omega_2^V}$ with $s\le q,r$. Then
$s\res\delta\in\mathbb P_\delta$ and $s\res\delta\le q,r$.

For each $i<\delta$, define the $\mathbb P_\delta$-name
\[
 \dot x_i^\delta=\bigcup_{n<\omega}
 \{(\check{(n,m)},r):r\in A_{i,n},\ m<\omega,\
 r\Vdash_{\mathbb P_{\omega_2^V}}\dot x_i(n)=m\}.
\]
Whenever $p\in G_{\omega_2^V}$, the unique condition in
$A_{i,n}\cap G_{\omega_2^V}$ belongs to $G_\delta$ and forces
the same value for $\dot x_i(n)$ and $\dot x_i^\delta(n)$.
Thus $\dot x_i[G_{\omega_2^V}]=\dot x_i^\delta[G_\delta]$ for
every $i<\delta$. Equivalently,
$(\forall i<\delta)\ p\Vdash_{\mathbb P_{\omega_2^V}}\dot x_i=\dot x_i^\delta$,
where each $\dot x_i^\delta$ on the right is regarded as a
$\mathbb P_{\omega_2^V}$-name via the canonical embedding.
Since $(\dot x_i^\delta:i<\delta)\in V$, we obtain
$(x_i:i<\delta)\in V[G_\delta]$ in every such extension.

For each $i<\delta$, we have $i+2<\delta$. Let $\dot d_i^\delta$
be the $\mathbb P_\delta$-name obtained from $\dot d_i$ via the
canonical embedding of $\mathbb P_{i+2}$ into $\mathbb P_\delta$.
Thus $d_i=\dot d_i^\delta[G_\delta]$ for each $i<\delta$.
Use $(\dot x_i^\delta:i<\delta)$ and $(\dot d_i^\delta:i<\delta)$
also for the $\mathbb P_\delta$-names for the two sequences.
Let $\Psi$ denote the following statement in the forcing language
of $\mathbb P_\delta$, with indexed expressions denoting their coordinates:
\begin{equation}\label{eq:common-prefix}
 (\exists\mu<\check\delta)(\forall i<\check\delta)\quad
 \sup\{n\in\check\omega:(\forall k\in[n,\dot d_i^\delta(n)]) \dot x_i^\delta(k)\le\dot d_\mu^\delta(k)\}=\check\omega .
\end{equation}
For any $G_{\omega_2^V}$ containing $p$, the interpretation of
\eqref{eq:common-prefix} in $V[G_\delta]$ is
\[
 (\exists\mu<\delta)(\forall i<\delta)\quad
 \slow(x_i,d_\mu,d_i).
\]
This assertion is absolute between $V[G_\delta]$ and
$V[G_{\omega_2^V}]$, since both sequences belong to the former
and the quantifiers range over ordinals below $\delta$ and natural
numbers. In the final model it is equivalent to
$\sup\{\mu_i:i<\delta\}<\delta$ by Claim~\ref{claim:minimum-implication}.

\smallskip\noindent\emph{Choosing the summand.}
Choose $p'\le p$ in $\mathbb P_\delta$ deciding $\Psi$.
Since the iterand at $\delta$ is $\PP\oplus\QQ$ and both summands
are nonempty, take $p''\le p'$ with $p''\res\delta=p'$ and
$\operatorname{supp}(p'')\subseteq\delta+1$ such that
\[
 p'\Vdash_{\mathbb P_\delta} p''(\delta)\in\{\varepsilon\}\times\mathbb Q_\varepsilon,
 \quad\text{where}\quad
 \varepsilon=\begin{cases}
  0&\text{if }p'\Vdash_{\mathbb P_\delta}\Psi,\\
  1&\text{if }p'\Vdash_{\mathbb P_\delta}\neg\Psi.
 \end{cases}
\]

Let $H_{\omega_2^V}$ be a $\mathbb P_{\omega_2^V}$-generic filter
over $V$ with $p''\in H_{\omega_2^V}$. For each
$\alpha\le\omega_2^V$, put
$H_\alpha=H_{\omega_2^V}\cap\mathbb P_\alpha$,
$R_\alpha=(\omega^\omega)^{V[H_\alpha]}$.
Since $p''\le p'\le p$ and $p'\in\mathbb P_\delta$, we have
$p'\in H_\delta$ and $p\in H_{\omega_2^V}$.
In $V[H_{\omega_2^V}]$ put
$X=\dot X[H_{\omega_2^V}]$, $\mathcal U=\dot{\mathcal U}[H_{\omega_2^V}]$,
and, for $i<\omega_2^V$, put
$U_i=\dot U_i[H_{\omega_2^V}]$, $\mu_i=\dot\mu_i[H_{\omega_2^V}]$,
$x_i=\dot x_i[H_{\omega_2^V}]$, $d_i=\dot d_i[H_{i+2}]$.
The conclusions above apply to these interpretations. In particular,
\eqref{eq:least} and Claim~\ref{claim:minimum-implication} hold, and
for each $i<\delta$, $x_i=\dot x_i^\delta[H_\delta]$ and
$d_i=\dot d_i^\delta[H_\delta]$. Also,
$p''\res(\delta+1)\in H_{\delta+1}$, so the generic filter for
$\dot{\mathbb A}_\delta[H_\delta]$ over $V[H_\delta]$ induced by
$H_{\delta+1}$ contains $p''(\delta)[H_\delta]$.

\par\Needspace{5\baselineskip}
\smallskip\noindent
\emph{Case 1. A common interval bound exists.}
$p'\Vdash_{\mathbb P_\delta}\Psi$.
Choose in $V[H_\delta]$ a witness $\mu<\delta$ to the existential
quantifier in the interpretation of \eqref{eq:common-prefix}.
Then $d_\mu\in\Mon^{V[H_\delta]}$ and $d_\mu\ge\id$.
By the choice of $p''(\delta)$, the generic filter for
$\PP\oplus\QQ$ contains $p''(\delta)[H_\delta]\in\{0\}\times\PP$.
Hence by Lemma~\ref{sum-forcing}, $V[H_{\delta+1}]$ is an extension
of $V[H_\delta]$ by $\PP$. Let $C=T_{d_\mu}$ be the compact set
of Proposition~\ref{prop:change-of-variables}, interpreted in
$V[H_{\omega_2^V}]$.

Fix $t\in C$. The quotient $\mathbb P_{\omega_2^V}/H_{\delta+1}$
has the Laver property in $V[H_{\delta+1}]$. By
Proposition~\ref{prop:change-of-variables}(2), applied with ground
model $V[H_\delta]$, there is $h\in R_\delta$ with $t\le h$.
Since $(d_i:i<\delta)$ dominates $R_\delta$, choose $i<\delta$
with $h\ls d_i$. By the definition of $U_i$ and $t\ls d_i$,
\[
 X\times\{z\in\omega^\omega:z\ls t\}
 \subseteq X\times\{z\in\omega^\omega:z\ls d_i\}\subseteq U_i.
\]
Thus
\[
 X\times\{z\in\omega^\omega:(\exists t\in C)\ z\ls t\}
 \subseteq\bigcup_{i<\delta}U_i.
\]
Since $\operatorname{cf}(\delta)=\omega_1$, Lemma~\ref{cover}(3)
gives $j<\delta$ such that
$X\times\{z\in\omega^\omega:(\exists t\in C)\ z\ls t\}\subseteq U_j$.
It remains to find $j\le i<\delta$ and $t\in C$ with $x_i\ls t$.

Put $Z=\{x_i:j\le i<\delta\}$. Since $(x_i:i<\delta)$ and
$[j,\delta)$ belong to $V[H_\delta]$, we have
$Z\in V[H_\delta]$, $Z\subseteq\Mon^{V[H_\delta]}$.
Work in $V[H_\delta]$ to verify the hypothesis of
Proposition~\ref{prop:change-of-variables}(1) for $Z$ and $a=d_\mu$.
Fix $q\in R_\delta$ with $q\ge\id$. Choose $j\le i<\delta$
with $q\ls d_i$, and choose $N$ with $q(n)\le d_i(n)$ for
every $n\ge N$. By the interpretation of \eqref{eq:common-prefix},
for infinitely many $n\ge N$, $x_i(k)\le d_\mu(k)$ for every
$k\in[n,d_i(n)]$. Since $[n,q(n)]\subseteq[n,d_i(n)]$ for such $n$,
\[
 \sup\{n\in\omega:(\forall k\in[n,q(n)])\ x_i(k)\le d_\mu(k)\}=\omega .
\]
Therefore Proposition~\ref{prop:change-of-variables}(1) gives, in
$V[H_{\delta+1}]$, some $j\le i<\delta$ and $t\in T_{d_\mu}$ with
$x_i\ls t$. In the final extension we still have $t\in C$ and
$x_i\ls t$, so
\[
 \begin{aligned}
 X\times\{z\in\omega^\omega:z\ls x_i\}
 &\subseteq X\times\{z\in\omega^\omega:z\ls t\}\\
 &\subseteq U_j\subseteq U_i,
 \end{aligned}
\]
contradicting \eqref{eq:least}.

\par\Needspace{5\baselineskip}
\smallskip\noindent
\emph{Case 2. There is no common interval bound.}
$p'\Vdash_{\mathbb P_\delta}\neg\Psi$.
By the choice of $p''(\delta)$, the generic filter for
$\PP\oplus\QQ$ contains $p''(\delta)[H_\delta]\in\{1\}\times\QQ$.
Hence by Lemma~\ref{sum-forcing}, $V[H_{\delta+1}]$ is an extension
of $V[H_\delta]$ by $\QQ$. Let $K\subseteq\Mon^{V[H_{\omega_2^V}]}$
be the compact set of Theorem~\ref{second} for the forcing at
stage $\delta$, with its definition interpreted in
$V[H_{\omega_2^V}]$. The quotient over $V[H_{\delta+1}]$ has the
Laver property, so \eqref{dominates} and \eqref{slow} both hold
for $K$ in the final extension.

By \eqref{dominates} of Theorem~\ref{second}, for each
$i<\delta$ there is $t\in K$ with $x_i\ls t$, since $x_i\in R_\delta$.
Hence for every $i<\delta$,
\[
 X\times\{z\in\omega^\omega:z\ls x_i\}
 \subseteq X\times\{z\in\omega^\omega:(\exists t\in K)\ z\ls t\}.
\]
By \eqref{eq:least},
$X\times\{z\in\omega^\omega:(\exists t\in K)\ z\ls t\}\not\subseteq U_i$
for every $i<\delta$. Since $\operatorname{cf}(\delta)=\omega_1$, Lemma~\ref{cover}(3)
implies
\[
 X\times\{z\in\omega^\omega:(\exists t\in K)\ z\ls t\}
 \not\subseteq\bigcup_{i<\delta}U_i.
\]
Choose $u\in X$, $z\in\omega^\omega$ and $y\in K$ such that
$(u,z)\notin\bigcup_{i<\delta}U_i$ and $z\ls y$.
Since $(u,z)\notin U_i$ for every $i<\delta$, we have
\[
 (\forall i<\delta)\quad
 X\times\{z\in\omega^\omega:z\ls y\}\not\subseteq U_i.
\]
By \eqref{slow} of Theorem~\ref{second}, there is
$a\in\Mon^{V[H_\delta]}$, $a\ge\id$, such that
\[
 \begin{gathered}
 (\forall q\in R_\delta,\ q\ge\id)\\
 \sup\{n\in\omega:(\forall k\in[n,q(n)])\ y(k)\le a(k)\}=\omega .
 \end{gathered}
\]
Choose $\mu<\delta$ with $a\ls d_\mu$ and take $N<\omega$
such that $a(k)\le d_\mu(k)$ for every $k\ge N$.
For each $i<\delta$, we have $d_i\in R_\delta$ and $d_i\ge\id$.
Use $q=d_i$ in the displayed assertion. For infinitely many
$n\ge N$ we obtain
$(\forall k\in[n,d_i(n)])\ y(k)\le a(k)\le d_\mu(k)$.
Thus
\[
 (\forall i<\delta)\quad
 \sup\{n\in\omega:(\forall k\in[n,d_i(n)])\ y(k)\le d_\mu(k)\}=\omega .
\]
By Claim~\ref{claim:minimum-implication}, the same $y$ and $\mu$
give $\mu_i\le\mu$ for every $i<\delta$. By \eqref{min}, the
interpretation of $\Psi$ holds in the final extension and, by
absoluteness, in $V[H_\delta]$, contrary to $p'\in H_\delta$
forcing $\neg\Psi$.
\end{proof}

\section{The first forcing}\label{first}

Recall that $F_p(u)(n)$ is at least $n$ and at least
$p(u\res(n+1))$. To obtain $z\ls F_p(u)$ in Theorem~\ref{main}(1),
we use the first inequality on intervals $[n,q(n)]$ satisfying
$(\forall k\in[n,q(n)])\ z(k)\le k$. Between such intervals we
choose sufficiently large values of $p$ along one branch $u$,
while preserving the possibility of repeating the construction
within each nonempty relatively open subset of a condition.

For Theorem~\ref{main}(2), for each ground-model tree with
nowhere dense body we obtain a single ground-model function
bounding $p_{\mathcal G}(s)$ at every level of that tree.
The Laver property implies that each branch in a further
extension belongs to the body of such a tree. The definition of the forcing permits us
to bound these values while varying the values of $p$ on branches
outside the tree.

\paragraph{Two selection arguments.}
We use iterated unboundedness to express the freedom to choose
the values of $p$ on successive branches. The first part of
Lemma~\ref{lem:clopenbranch} controls the gaps between intervals.
The second gives the finite sets needed for the Laver property
while preserving this freedom.

\begin{definition}
A subset of $\Mon^0=\{()\}$ is \emph{large} if it is nonempty.
For $H\subseteq\Mon^{k+1}$ and $x\in\Mon$ put
$H_x=\{\vec y:(x,\vec y)\in H\}$. We say that $H$ is large if
$\{x:H_x\text{ is large}\}$ is unbounded for $\leq^*$.
\end{definition}

In dimension one this is unboundedness. In dimension two, $H$ is
large exactly when for each $g\in\omega^\omega$ there is $x\not\ls g$
such that for each $h\in\omega^\omega$ there is $y\not\ls h$ with
$(x,y)\in H$. Supersets of large sets are large, by induction.

\begin{lem}\label{lem:clopenbranch}
Let $H\subseteq\Mon^k$ be closed and large.
\begin{enumerate}
\item If $k>0$, there is
$d\geq\id$ such that for each infinite $A\subseteq\omega$
some $x$ with $H_x$ large satisfies
$x(d(n))>j$ $(n,j\in A\text{ consecutive},\ n<j)$.
\item Let $Y=\prod_n E_n$ with each $E_n$ finite and nonempty.
If $J\subseteq H\times Y$ is closed and projects onto $H$, then
for every sequence $(w(n))_{n<\omega}$ of positive integers with
$w(n)\to\infty$, there are
$S_n\subseteq E_n$, $|S_n|\leq w(n)$, such that
$J\cap(H\times\prod_n S_n)$ has large first projection.
\end{enumerate}
\end{lem}

\begin{proof}
We first prove a one-dimensional result with an extra
$\omega^\omega$ coordinate for the induction.

\begin{claim}\label{claim:one-dimensional}
Let $(E_r)_{r<\omega}$ be a sequence of nonempty finite sets, put
$Y=\prod_{r<\omega} E_r$, and let $w:\omega\to\omega\setminus\{0\}$
satisfy $w(r)\to\infty$. Let $F\subseteq\Mon\times Y\times\omega^\omega$
be closed with unbounded first projection. There is $d\in\omega^\omega$
with $d\ge\id$ such that for every infinite
$A\subseteq\omega$ some $(x,v,b)\in F$ satisfies
$x(d(n))>j$ $(n,j\in A\text{ consecutive},\ n<j)$.
There are also sets $S_r\subseteq E_r$, $|S_r|\le w(r)$ for each $r<\omega$,
such that $F\cap(\Mon\times\prod_{r<\omega}S_r\times\omega^\omega)$
has unbounded first projection.
\end{claim}
\begin{proof}
Enumerate the basic open sets $U_i$ for which the first projection
of $F\cap U_i$ is bounded, using a countable index set $I\subseteq\omega$.
Choose a bound $g_i\in\omega^\omega$ for each $i\in I$ and put
\[
 g(n)=\max(\{0\}\cup\{g_i(n):i\in I,\ i\le n\}),\qquad
 K=F\setminus\bigcup_{i\in I}U_i .
\]
The first projection of $F\setminus K$ is bounded by $g$ for
$\ls$, so $K$ is closed and nonempty. Let $U$ be a basic open set meeting $K$.
If the first projection of $K\cap U$ were bounded by $g'$,
then $\max\{g,g'\}$ would bound the first projection of
$F\cap U$, contradicting the definition of $K$. Thus every
nonempty relatively open subset of $K$ has unbounded first projection.

Use the tree of finite sets $t\subseteq\omega$ containing $0$,
with children $t\cup\{j\}$ for $j>\max t$. We construct points
$z_t=(x_t,v_t,b_t)\in K$ and integers
$0=m(0)\le d(0)<m(1)\le d(1)<\cdots$.
At stage $n$ we have $m(n)$ and choose all $z_t$ with $\max t=n$.
Start with any $z_{\{0\}}\in K$. If $n>0$, put $s=t\setminus\{n\}$
and take $z_t$ from the sequence reserved for $s$ at stage $\max s$,
so that
\[
 x_t(d(\max s))>n,\qquad v_t\res m(n)=c_s\res m(n).
\]
This is possible since the first coordinates of that sequence
tend to infinity at $d(\max s)$ and the second coordinates converge
to $c_s$.

For each $t$ with $\max t=n$, put
\[
 \begin{split}
 K_t=\{(x,v,b)\in K: &x\res m(n)=x_t\res m(n),\quad
 v\res m(n)=v_t\res m(n),\\
 &b\res m(n)=b_t\res m(n)\}.
 \end{split}
\]
Since $z_t\in K_t$ and $K_t$ is relatively clopen in $K$,
its first projection is unbounded,
so for some $j_t$ the values of $x(j_t)$ on $K_t$ are unbounded
in $\omega$. Otherwise the coordinatewise maxima would give a bound.
Set
\[
 d(n)=\max\bigl(\{m(n)\}\cup
                  \{j_t:0\in t\subseteq\{0,\ldots,n\},\ \max t=n\}\bigr).
\]
By monotonicity, the values of $x(d(n))$ are unbounded on each
$K_t$. In each $K_t$ reserve a sequence along which these values
tend to infinity and the second coordinates converge to some
$c_t\in Y$, using compactness of $Y$. Choose $m(n+1)>d(n)$
so that $w(r)\ge 2^{n+1}$ for every $r\ge m(n+1)$.

For an infinite $A\subseteq\omega$, enumerate $A\cup\{0\}$
in increasing order as $(a_i)_{i<\omega}$ and set
$t_i=\{a_0,\ldots,a_i\}$. By construction, for $l\ge i$,
\[
 x_{t_l}\res m(a_i)=x_{t_i}\res m(a_i),\quad
 v_{t_l}\res m(a_i)=v_{t_i}\res m(a_i),\quad
 b_{t_l}\res m(a_i)=b_{t_i}\res m(a_i).
\]
Since $m(a_i)\to\infty$, the sequence $(z_{t_i})_i$
converges to some $(x,v,b)\in K$. As $d(a_i)<m(a_{i+1})$,
$x(d(a_i))=x_{t_{i+1}}(d(a_i))>a_{i+1}$.
In particular, $x(d(n))>j$ whenever $n,j\in A$ are consecutive
and $n<j$. Given any $g\in\omega^\omega$, we can choose
$a_{i+1}>\max\{a_i,g(d(a_i))\}$ for every $i$, so the resulting
$x$ satisfies $x(d(a_i))>g(d(a_i))$ for each $i<\omega$.
Since $(d(a_i))_{i<\omega}$ is strictly increasing, $x\not\ls g$.

For $m(n)\le r<m(n+1)$, take the last node $t=t_i$ on the
branch with $\max t\le n$ and the next node $s=t_{i+1}$.
Then $\max s\ge n+1$, so
$r<m(n+1)\le m(\max s)$, $v(r)=v_s(r)=c_t(r)$.
Put
$S_r=\{c_t(r):0\in t\subseteq\{0,\ldots,n\}\}$.
There are $2^n$ possible $t$, so $|S_r|\le 2^n\le w(r)$.
Thus all branch limits have second coordinate in $\prod_r S_r$,
and their first coordinates are unbounded.
\end{proof}

To apply Claim~\ref{claim:one-dimensional} successively we
need to represent largeness of a section by a closed relation
with one extra real coordinate.

\begin{claim}\label{claim:closed-large}
Let $Z$ be a closed subspace of a countable product of countable discrete
spaces and let $R\subseteq Z\times\Mon^k\times\omega^\omega$ be closed.
For $p\in Z$, put $R_p=\{(\vec x,b):(p,\vec x,b)\in R\}$.
There is a closed set $C\subseteq Z\times\omega^\omega$ such that
for each $p\in Z$,
\[
 \{\vec x\in\Mon^k:(\exists b\in\omega^\omega)\ (\vec x,b)\in R_p\}
 \text{ is large}\iff (\exists b\in\omega^\omega)\ (p,b)\in C.
\]
\end{claim}
\begin{proof}
Fix a bijection $\pi:\omega\times\omega\to\omega$.
For a sequence $(f_i)_{i<\omega}$ of functions $f_i\in\omega^\omega$,
the corresponding $f\in\omega^\omega$ is defined by
$f(\pi(i,n))=f_i(n)$ $(i,n<\omega)$.
Conversely, for $f\in\omega^\omega$ set $f_i(n)=f(\pi(i,n))$.
These maps are continuous inverses by the product topologies. For $k=0$ take
$C=\{(p,b):(p,(),b)\in R\}$.
For $k=1$, the construction in the proof of Claim~\ref{claim:one-dimensional},
with $Y$ a singleton, shows that an unbounded projection admits a choice of
$m,d\in\omega^\omega$ and pairs $(x_t,b_t)\in\Mon\times\omega^\omega$
for all finite $t\subseteq\omega$ with $0\in t$, satisfying
\[
 \begin{gathered}
 m(0)=0,\qquad m(n)\le d(n)<m(n+1)\quad(n<\omega),\\
 (p,x_t,b_t)\in R\quad(0\in t\subseteq\omega,\ |t|<\omega).
 \end{gathered}
\]
For every such $t$ and each $j>\max t$, put $s=t\cup\{j\}$.
Require
\[
 \begin{gathered}
 x_s\res m(\max t)=x_t\res m(\max t),\qquad
 b_s\res m(\max t)=b_t\res m(\max t),\\
 x_s(d(\max t))>j .
 \end{gathered}
\]
These are closed requirements on $p$ and the countable family
of functions: the conditions $(p,x_t,b_t)\in R$ are closed,
and any violation of the other requirements is determined by
finitely many coordinates. Conversely, any such family gives
limits $(x,b)\in R_p$ along branches with unbounded first
projection, by the branch-limit calculation in the proof of
Claim~\ref{claim:one-dimensional}. To express the existence
of the family using one real, enumerate the finite subsets of
$\omega$ that contain $0$ without repetitions as $(t_i)_{i<\omega}$.
For $m,d,(x_{t_i},b_{t_i})_{i<\omega}$ define $f\in\omega^\omega$
by
\[
 \begin{aligned}
 f(\pi(0,n))&=m(n),&
 f(\pi(1,n))&=d(n),\\
 f(\pi(2i+2,n))&=x_{t_i}(n),&
 f(\pi(2i+3,n))&=b_{t_i}(n)
                       &&(i,n<\omega).
 \end{aligned}
\]
Conversely, these equalities recover $m,d,x_{t_i},b_{t_i}$
from every $f\in\omega^\omega$. Let $C\subseteq Z\times\omega^\omega$
consist of the pairs $(p,f)$ for which the recovered functions
satisfy the displayed closed requirements. Since recovering
each function from $f$ is continuous, $C$ is closed. The first
projection of $R_p$ is unbounded if and only if
$(\exists f\in\omega^\omega)\ (p,f)\in C$.

For $k>1$, apply the one-dimensional case to the coordinate
$x_k$ of $(p,x_1,\ldots,x_k,b)\in R$, treating
$(p,x_1,\ldots,x_{k-1})$ as parameters.
We obtain a closed relation $C'$ such that
\[
 \begin{split}
 &\{x_k:(\exists b)\ (p,x_1,\ldots,x_k,b)\in R\}
       \text{ is unbounded}\\
 &\qquad\Longleftrightarrow\quad
 (\exists b')\ (p,x_1,\ldots,x_{k-1},b')\in C'.
 \end{split}
\]
Iterating the definition of largeness $k-1$ times shows that the
first projection of $R_p$ onto $\Mon^k$ is large if and only if
the set
\[
 \{(x_1,\ldots,x_{k-1}):(\exists b')\ (p,x_1,\ldots,x_{k-1},b')\in C'\}
\]
is large. Indeed, this is the set of all $(k-1)$-tuples
whose sections in the $x_k$ coordinate of the projection are
unbounded. Apply the induction hypothesis
in dimension $k-1$ to $C'$.
\end{proof}

For Lemma~\ref{lem:clopenbranch}(1), apply
Claim~\ref{claim:closed-large} to $H$ with parameter $x$ and
a dummy real coordinate. Thus $\{x:H_x\text{ is large}\}$ is
the unbounded projection of a closed relation. Apply
Claim~\ref{claim:one-dimensional} with $Y$ a singleton to obtain $d$.

To prove Lemma~\ref{lem:clopenbranch}(2), if $k=0$, choose $((),v)\in J$
and put $S_n=\{v(n)\}$ for every $n$. Suppose the assertion holds in
dimension $k$ and $H$ has
dimension $k+1$.
Put $e(n)=\lfloor\sqrt{w(n)}\rfloor$ and
$Y'=\prod_n[E_n]^{\leq e(n)}$. For $(x,S)\in\Mon\times Y'$
require that
\[
 \{\vec y:(\exists v\in\textstyle\prod_n S_n)\
                         ((x,\vec y),v)\in J\}
 \quad\text{is large}.
\]
For each $n$ choose a bijection $b_n:E_n\to|E_n|$. The map
$v\mapsto(b_n(v(n)))_{n<\omega}$ is a homeomorphism of $Y$ onto the
closed subspace $\prod_n|E_n|$ of $\omega^\omega$. For $f$ in
that subspace, let $v_f(n)=b_n^{-1}(f(n))$. The relation
\[
 \begin{split}
 \{((x,S),\vec y,f): &x\in\Mon,\ S\in Y',\ \vec y\in\Mon^k, f\in\textstyle\prod_n|E_n|,\\
 &((x,\vec y),v_f)\in J,\ (\forall n)\ v_f(n)\in S_n\}
 \end{split}
\]
is closed, with parameter space $\Mon\times Y'$. By
Claim~\ref{claim:closed-large}, the pairs $(x,S)$ satisfying the
largeness requirement form the projection of a closed relation.
For each $x$, the section $J_x=\{(\vec y,v):((x,\vec y),v)\in J\}$
is closed and projects onto $H_x$. By induction, if $H_x$ is
large, some $S\in Y'$ satisfies the largeness requirement.
Since $H$ is large, the set of such $x$ is unbounded.
Claim~\ref{claim:one-dimensional}, applied with $Y'$ and widths $e(n)$,
gives sets $\mathcal S_n\subseteq[E_n]^{\le e(n)}$,
$|\mathcal S_n|\le e(n)$, such that for an unbounded set of $x$,
some $S\in\prod_n\mathcal S_n$ satisfies the requirement.
For each $n$ put $T_n=\bigcup\mathcal S_n$. Then
\[
 T_n\subseteq E_n,\qquad
 |T_n|\le\sum_{B\in\mathcal S_n}|B|
       \le|\mathcal S_n|e(n)\le e(n)^2\le w(n).
\]
For unboundedly many $x$ there is $S$ satisfying the largeness
requirement with $S_n\subseteq T_n$ for every $n$. Hence
\[
 \begin{split}
 &\{\vec y:(\exists v\in\textstyle\prod_n S_n)\ ((x,\vec y),v)\in J\}\\
 &\qquad\subseteq
 \{\vec y:(\exists v\in\textstyle\prod_n T_n)\ ((x,\vec y),v)\in J\}.
 \end{split}
\]
The first set is large, so the second is large. This proves (2).
\end{proof}

\paragraph{Conditions and the generic function.}
For $s\in 2^{<\omega}$ write $[s]=\{u\in 2^\omega:s\subseteq u\}$.
Let $\mathcal X$ be the space of all functions
$p:2^{<\omega}\setminus\{\emptyset\}\to\omega$ with the product topology.
For $p\in\mathcal X$ and $h<\omega$ define
$[p]_h=\{p'\in\mathcal X:(\forall s\in 2^{<\omega},\ 0<|s|\leq h)\ p'(s)=p(s)\}$.
The sets $[p]_h$ form a countable clopen base. By the formula for
$F_p$ before Theorem~\ref{main}, the map
$(p,u)\mapsto F_p(u)$ is continuous since its $n$th coordinate depends
only on $u\res(n+1)$ and the corresponding entry of $p$.

For a finite binary sequence $r$ ending in $1$ put
$D_r=\{r^\frown 0^j:j<\omega\}$. The sets $D_r$ are pairwise
disjoint, since deleting the trailing zeros recovers $r$.
Given distinct such $r_1,\ldots,r_k$, a point $b\in \mathcal X$ and
$\vec x\in\Mon^k$, define
\[
 b_{\vec r}[\vec x](s)=
 \begin{cases}
 x_i(|s|-1)&s\in D_{r_i},\\
 b(s)&\text{otherwise}.
 \end{cases}
\]
For $k=0$ this gives $b_{()}[()]=b$. The map is continuous in $\vec x$.

For $n+1\ge|r_i|$, we have
$b_{\vec r}[\vec x]((r_i^\frown0^\omega)\res(n+1))=x_i(n)$.
Since the sets $D_{r_i}$ are disjoint, changing one $x_i$ does
not change the values on the other $D_{r_j}$.
The definition below will allow an additional branch to be
placed first in the tuple, so that we can choose its function
while the section in the remaining coordinates is large.

\begin{definition}
For $W\subseteq\mathcal X$ and a finite tuple
$\vec t=(t_1,\ldots,t_k)$ of finite binary sequences, write
$\Phi_{\vec t}(W)$ if there are $b\in\mathcal X$ and distinct
binary sequences $r_i$ ending in $1$, with $t_i\subseteq r_i$,
such that
\[
        \{\vec x\in\Mon^k:b_{\vec r}[\vec x]\in W\}
        \quad\text{is large}.
\]
For $k=0$ this means $W\ne\emptyset$. The entries of $\vec t$
may repeat. The conditions $P\in\PP$ are the nonempty closed sets
$P\subseteq\mathcal X$ such that
\[
 \Phi_{\vec t}(W)\quad\text{for every nonempty relatively open }
 W\subseteq P\text{ and every }\vec t .
\]
The order is inclusion, with smaller sets stronger.
\end{definition}

It suffices to consider $W=P\cap[p]_h\ne\emptyset$ since
$\Phi_{\vec t}$ is preserved by enlarging $W$. Each such $W$ is
itself a condition. If $t_i\subseteq t'_i$ for every $i$, then
$\Phi_{\vec t'}(W)$ implies $\Phi_{\vec t}(W)$.

For example, to prove $\Phi_{\vec t}([p]_h)$ choose distinct
extensions $r_i$ ending in $1$ with $|r_i|>h$ and take $b=p$.
For $0<|s|\le h$ we have $s\notin\bigcup_i D_{r_i}$, so
$b_{\vec r}[\vec x](s)=p(s)$ for every $\vec x\in\Mon^k$.
Consequently
$\{\vec x\in\Mon^k:b_{\vec r}[\vec x]\in[p]_h\}=\Mon^k$
is large. Thus $\mathcal X\in\PP$. Since each closed set is
determined by the basic open sets disjoint from it and the base
is countable, $|\PP|\le 2^{\aleph_0}$.

No singleton $\{p\}$ satisfies $\Phi_{(t)}$. Indeed, for any
potential witnesses $b,r$, if $b_{(r)}[(x)]=p$, then
$x(n)=p(r^\frown 0^{n+1-|r|})$ $(n\ge |r|-1)$.
These functions $x$ form a bounded family for $\ls$, so they
cannot witness $\Phi_{(t)}(\{p\})$.

\phantomsection\label{first-generic}
Let $\mathcal G$ be $\PP$-generic over $V$.
For every $h<\omega$ the conditions fixing all values through
level $h$ are dense, since $P\cap[p]_h\le P$ whenever $p\in P$.
By compatibility of members of $\mathcal G$, the rule
\[
 p_{\mathcal G}(s)=m\quad\Longleftrightarrow\quad
 (\exists P\in\mathcal G)\ \{p(s):p\in P\}=\{m\}
\]
defines a function on the nonempty finite binary sequences.
Given any ground-model $b\in\mathcal X$ and any $P\in\PP$,
take $p\in P$ with $p\ne b$ and choose $s$ with $p(s)\ne b(s)$.
Then $P\cap[p]_{|s|}$ forces
$p_{\mathcal G}(s)=p(s)\ne b(s)$, so $p_{\mathcal G}\notin V$.
For every $P\in\mathcal G$ and every $h$, compatibility with
a condition fixing all values at sequences of length at most $h$ gives
$p\in P\cap V$ with
$(\forall s\in2^{<\omega},\ 0<|s|\le h)\ p(s)=p_{\mathcal G}(s)$.

Put $F=F_{p_{\mathcal G}}$ and $T=F[2^\omega]$. This compact set is
homeomorphic to $2^\omega$ in every extension.

\paragraph{Domination on a cylinder.}
To prove Theorem~\ref{main}(1) we must choose $q$ before $z$ is
known. At a starting point $m$ of an interval on which $z\le\id$,
monotonicity gives $z(j)\le z(m)\le m$ for $j<m$. Thus we can
prepare for all possible initial segments of $z$ at stage $m$.
Lemma~\ref{lem:clopenbranch}(1) gives the values needed for the
gaps between intervals.

\begin{lem}\label{lem:clopencapture}
For each $P\in\PP$ there is $q\geq\id$ such that for every $z\in\Mon$
with $\slow(z,\id,q)$ and every binary cylinder $[s]$ some $Q\leq P$
forces $(\exists u\in[s])\ z\leq^*F_{p_{\mathcal G}}(u)$.
\end{lem}
\begin{proof}
Enumerate all pairs $(W_i,\vec t_i)$ of a basic open set of
$\mathcal X$ and a finite tuple of binary sequences, starting with
$(\mathcal X,())$. At stage $m$ consider $i\le m$, $t\in2^m$ and
$\tau\in\{0,\ldots,m\}^m$. Put
\[
 C=\{p\in P\cap W_i:(\forall j<m)\
 \tau(j)\leq 2\max\{j,p(t\res(j+1))\}+t(j)\}.
\]
If $C\ne\emptyset$, it is clopen in $P$. By $\Phi_{(t,\vec t_i)}(C)$
choose $b$ and $(r,\vec r)$ with $t\subseteq r$ so that
$H=\{(x,\vec y):b_{(r,\vec r)}[(x,\vec y)]\in C\}$
is large. It is closed by continuity. Choose $d$ by
Lemma~\ref{lem:clopenbranch}(1), and replace $d(n)$ by $\max\{d(n),|r|\}$ if necessary.
For $x\in\Mon$ the replacement preserves the inequalities
because $x(d(n))\le x(\max\{d(n),|r|\})$.
Write $d_{m,i,t,\tau}$ for the function chosen for these data.
Put
\[
 \begin{split}
 q(n)=\max\bigl(\{n\}\cup\{d_{m,i,t,\tau}(n): &m\le n,\ i\le m,\ t\in 2^m,\\
 &\tau\in\{0,\ldots,m\}^m,\ C\ne\emptyset\}\bigr).
 \end{split}
\]
Only finitely many choices were made at each $m$, so $q$ is
well defined.

Now fix $z\in\Mon$ with $\slow(z,\id,q)$ and a finite binary $s$. Put
\[
 A=\{n\geq |s|:(\forall j\in[n,q(n)])\ z(j)\leq j\},\qquad N=\min A.
\]
Here $A$ is infinite by hypothesis. Let
\[
 Q=\{p\in P:(\exists u\in[s])(\forall j\ge N)\ z(j)\le F_p(u)(j)\}.
\]
The relation
$\{(p,u)\in P\times[s]:(\forall j\ge N)\ z(j)\le F_p(u)(j)\}$
is closed by continuity. Since $[s]$ is compact, its projection
$Q$ is closed.

Fix $m\in A$. Then $z(j)\le m$ for $j<m$. Consider any
$i\le m$, $t\in2^m$ extending $s$, and $\tau\in\{0,\ldots,m\}^m$
agreeing with $z$ on $[N,m)$, with arbitrary values below $N$.
Suppose the corresponding $C$ is nonempty. Using the choices
made for these data, take $x$ with $H_x$ large and
$x(d(n))>n'$ for consecutive $n,n'\in A$ with $n<n'$.
For every $\vec y\in H_x$ take
$p=b_{(r,\vec r)}[(x,\vec y)]$ and $u=r^\frown0^\omega$.
Then $u\in[s]$ and $t\subseteq u$. Since $p\in C$ and
$\tau=z$ on $[N,m)$, we have $z(j)\le F_p(u)(j)$ for every
$j\in[N,m)$. For $m\le j$ take consecutive $n,n'\in A$ with
$m\le n\le j<n'$. Since $m\le n$, the definition of $q$ gives
$q(n)\ge d_{m,i,t,\tau}(n)=d(n)$. If $j\le q(n)$, then
$j\in[n,q(n)]$ and $z(j)\le j\le F_p(u)(j)$.
Otherwise $j>q(n)\geq d(n)\geq|r|$, so
\[
 z(j)\leq z(n')\leq n'<x(d(n))\leq x(j)
       =p(u\res(j+1))\le F_p(u)(j).
\]
Put $b'=b_{(r)}[(x)]$. The disjointness of the $D_r$ gives
$b'_{\vec r}[\vec y]=b_{(r,\vec r)}[(x,\vec y)]\in Q\cap W_i$ $(\vec y\in H_x)$.
Thus $\Phi_{\vec t_i}(Q\cap W_i)$ holds since $H_x$ is large.

Take $m=N$, $i=0$, any $t\in 2^N$ extending $s$, and
$\tau=0^N$. Then $C=P\ne\emptyset$, so the preceding argument
gives $Q\ne\emptyset$.
If $p\in Q\cap W_i$, take $u\in[s]$ satisfying
$(\forall j\ge N)\ z(j)\le F_p(u)(j)$ and choose $m\in A$
with $m\ge i$. Set
\[
 t=u\res m,\qquad \tau(j)=
 \begin{cases}
  0,&j<N,\\
  z(j),&N\le j<m .
 \end{cases}
\]
For $j<m$, $\tau(j)\le z(m)\le m$, and
$\tau(j)\le F_p(u)(j)=2\max\{j,p(t\res(j+1))\}+t(j)$.
Thus $\tau\in\{0,\ldots,m\}^m$ and $p\in C$.
This proves $\Phi_{\vec t_i}(Q\cap W_i)$ whenever
$Q\cap W_i\ne\emptyset$, so $Q$ is a condition.

In the extension with $Q\in\mathcal G$, for each $h\ge N$ choose
$p_h\in Q\cap V$ agreeing with $p_{\mathcal G}$ on all
sequences of length at most $h$. By the definition of $Q$ there
is $u_h\in[s]$ with
$(\forall j\in[N,h))\ z(j)\le F_{p_h}(u_h)(j)=F_{p_{\mathcal G}}(u_h)(j)$.
Therefore the sets
$\{u\in[s]:(\forall j\in[N,h))\ z(j)\le F_{p_{\mathcal G}}(u)(j)\}$
are nonempty, closed and decreasing with $h$. Compactness of $[s]$
gives $u\in[s]$ with
$(\forall j\ge N)\ z(j)\le F_{p_{\mathcal G}}(u)(j)$.
\end{proof}

Given $Z$ satisfying \eqref{gaps} of Theorem~\ref{main} and any $P\in\PP$, take $q$ from
Lemma~\ref{lem:clopencapture}. In $V$, choose $z\in Z$ with $\slow(z,\id,q)$. This proves
Theorem~\ref{main}(1) by density, even with the domain
restricted to any specified cylinder.

\paragraph{Fusion.}
Within each set constructed at a fusion step, the values of the functions vary only outside the prescribed tree.
This gives a bound on the tree while the same construction
establishes properness and the Laver property.

A binary tree $\mathcal T\subseteq2^{<\omega}$ is closed under initial
segments. Put $[\mathcal T]=\{u\in 2^\omega:(\forall n)\ u\res n\in \mathcal T\}$.
The set $[\mathcal T]$ is nowhere dense exactly when every
$s\in2^{<\omega}$ has an extension $t\in2^{<\omega}\setminus\mathcal T$.
We allow the empty tree.

\begin{lem}\label{fusion}
The forcing $\PP$ is proper and has the Laver property.
For each binary tree $\mathcal T\in V$ with $[\mathcal T]$ nowhere
dense it forces that
some $h_{\mathcal T}\in\omega^\omega\cap V$ satisfies
$(\forall n)(\forall s\in \mathcal T\cap2^{n+1})\ p_{\mathcal G}(s)\le h_{\mathcal T}(n)$.
\end{lem}
\begin{proof}
Fix $P\in\PP$ and a tree $\mathcal T$ with $[\mathcal T]$ nowhere
dense. Fix a sequence $(E_n)_n\in V$ of nonempty finite sets and
put $Y=\prod_n E_n$. Let $\dot v$ be a name with
$P\Vdash\dot v\in\prod_n E_n$. To verify the definition of $\PP$ it
suffices to consider tuples $\vec t=(t_1,\ldots,t_k)$ with
$t_i\notin\mathcal T$ for every $i$, since each $s\in2^{<\omega}$
has an extension $t\notin\mathcal T$.

Take a countable $M\prec H(\theta)$ for a sufficiently large
regular $\theta$, with $P,\mathcal T,\dot v,(E_n)_n,\PP\in M$.
The relation $Q\Vdash\dot v\res h=u$, for $Q\le P$,
$h<\omega$ and $u\in\prod_{n<h}E_n$, belongs to $M$.
Indeed, this assertion reduces to forcing membership of the
$h$ ordered pairs of $u$ in the graph $\dot v$, and atomic
forcing is definable in $H(\theta)$.

\begin{claim}\label{claim:first-fusion-step}
For $R\le P$ and a tuple $\vec t$ of nodes outside $\mathcal T$,
there are $b\in\mathcal X$, a finite union $I$ of sets $D_r$
disjoint from $\mathcal T$, a set $A\subseteq R$ and sets
$S_n\subseteq E_n$ of size at most $n+1$ with the following
properties. We have $\Phi_{\vec t}(A)$. Each $p\in A$ agrees
with $b$ off $I$. For every $p\in A$ and $h<\omega$ there are
$R'\le R$ and $u\in\prod_{n<h}S_n$ such that
\[
 R'\subseteq[p]_h,\qquad R'\Vdash\dot v\res h=u.
\]
\end{claim}
\begin{proof}
Choose $b,\vec r$ by $\Phi_{\vec t}(R)$, where $k$ is the length
of $\vec t$, and put
$H=\{\vec x\in\Mon^k:b_{\vec r}[\vec x]\in R\}$.
This set is large and closed. Put $I=\bigcup_{i=1}^k D_{r_i}$,
so $I=\emptyset$ if $k=0$. Every $s\in D_{r_i}$ extends
$t_i\notin\mathcal T$, so $I\cap\mathcal T=\emptyset$.
Consider the relation
\[
 \begin{split}
 J=\{(\vec x,v)\in H\times Y:(\forall h<\omega)(\exists R'\le R)\quad
 &R'\subseteq[b_{\vec r}[\vec x]]_h\ \wedge\\
 &R'\Vdash\dot v\res h=v\res h\}.
 \end{split}
\]
For fixed $h$, the assertion depends only on the entries of
$b_{\vec r}[\vec x]$ through length $h$ and on $v\res h$.
Thus $J$ is closed. Fix $\vec x\in H$ and $h<\omega$.
The set $R\cap[b_{\vec r}[\vec x]]_h$ is a condition.
Choose $R'$ below this condition and $u\in\prod_{n<h}E_n$
with $R'\Vdash\dot v\res h=u$. Every $v\in Y$ extending $u$
satisfies the requirement at $h$. The sets of $v$ satisfying
this requirement are therefore nonempty clopen sets, and they
decrease as $h$ increases. Compactness of $Y$ gives
$(\exists v\in Y)\ (\vec x,v)\in J$. Hence $J$ projects onto $H$.

Apply Lemma~\ref{lem:clopenbranch}(2) with widths $n+1$ to
obtain $S_n\subseteq E_n$, $|S_n|\le n+1$, such that the first
projection of $J\cap(H\times\prod_n S_n)$ is large. Put
\[
 A=\{b_{\vec r}[\vec x]:\vec x\in H,\
       (\exists v\in\textstyle\prod_n S_n)\ (\vec x,v)\in J\}.
\]
Then $\Phi_{\vec t}(A)$ holds by the choice of the $S_n$.
The agreement off $I$ follows from the definition of
$b_{\vec r}[\vec x]$, and the forcing assertion follows from
the definition of $J$.
\end{proof}

\emph{Construction.}
Enumerate $\{\mathcal D\in M:\mathcal D\subseteq\PP\text{ is dense}\}$
as $(\mathcal D_n)_n$.
For each $m>0$, fix $i_m<m$ such that
$\sup\{m\in\omega:0<m,\ i_m=i\}=\omega$ for every $i<\omega$. For instance, concatenate $(0),(0,1),(0,1,2),\ldots$.
Regard $i_m$ as the parent of $m$ for $m>0$.
At stage $0$ set $P_0=P$ and $\vec t_0=()$. At each stage
$m>0$, let $i=i_m$. The pair $(p_m,\vec t_m)$ assigned to $m$
at stage $i$ satisfies $p_m\in A_i\cap M$.
By the conclusion of Claim~\ref{claim:first-fusion-step} at $p_m$
and $h=m$, and by elementarity, choose $Q\in M$ and
$u\in\prod_{n<m}S_n^i$ with
\[
 Q\le P_i,\qquad Q\subseteq[p_m]_m,\qquad
 Q\Vdash\dot v\res m=u.
\]
By density and elementarity choose a decreasing sequence
$(R_j:j<m)$ below $Q$ with $R_j\in\mathcal D_j\cap M$ for
$j<m$. Set $P_m=R_{m-1}$.

At every stage $m$, including $0$, apply
Claim~\ref{claim:first-fusion-step} to $P_m,\vec t_m$.
By elementarity take the resulting $b_m,I_m,A_m,(S_n^m)_n$
in $M$. Assign to the children of $m$ all pairs $(p,\vec t)$
with $p\in A_m\cap M$ and $\vec t$ a finite tuple of nodes
outside $\mathcal T$, repeating each pair infinitely often.
There are only countably many such pairs, and $A_m\cap M$
is dense in $A_m$ by elementarity since every basic open set
of $\mathcal X$ belongs to $M$.

Put $P^*=\overline{\bigcup_i A_i}\subseteq P$. Each basic open
$W=[p]_h$ meeting $P^*$ meets some $A_i\cap M$. Given any tuple
$\vec t$ of nodes outside $\mathcal T$, choose a child $m\ge h$
of $i$ with $\vec t_m=\vec t$ and $p_m\in W$. Then
$A_m\subseteq P_m\subseteq W$. Since $A_m\subseteq P^*$ and
$\Phi_{\vec t}(A_m)$ holds, we have $\Phi_{\vec t}(W\cap P^*)$.
Thus $P^*$ is a condition.

\emph{Predensity.}
Fix $n$. We show that the $P_m$ with $i_m\le n<m$ are predense
below $P^*$. Every $p\in A_i$ agrees with $b_i$ outside $I_i$.
We use this fact to find, in each $R\le P^*$, a nonempty relatively
open subset disjoint from $A_0,\ldots,A_n$.

Given such an $R$, choose a sequence $t$ ending
in $1$ longer than all the finitely many sequences defining the
sets $I_i$ for $i\leq n$. By $\Phi_{(t)}(R)$ there is a set of nodes
$D_r$, $r$ extending $t$, disjoint from those $I_i$.
The corresponding functions $x$ form an unbounded family.
Choose one exceeding $j\mapsto\max_{i\le n} b_i((r\cat 0^\omega)\res(j+1))$
at some $j\ge |r|$. For $s=(r\cat 0^\omega)\res(j+1)$ the
associated $p\in R$ satisfies $p(s)>\max_{i\le n}b_i(s)$.
Choose $h>\max\{|s|,n+1\}$ and put $W=[p]_h$.
Then $W\cap A_i=\emptyset$ for every $i\le n$.
For each $p'\in W\cap\bigcup_j A_j$, take the least $m>n$
with $p'\in P_m$. Such an $m$ exists since
$W\cap A_i=\emptyset$ for $i\le n$ and $A_j\subseteq P_j$.
If $i_m>n$, then $p'\in P_m\subseteq P_{i_m}$ with
$n<i_m<m$, contrary to minimality.
If $m\ge h$, then $p'\in[p_m]_m\cap[p]_h$ implies
$p_m\in[p]_h=W$. This contradicts
$p_m\in A_{i_m}$ and $W\cap A_{i_m}=\emptyset$.
Consequently
\[
 W\cap\bigcup_{j<\omega}A_j
 \subseteq\bigcup_{\substack{m<h\\ i_m\le n<m}}P_m.
\]
The right-hand side is a finite union of closed sets. Since
$W$ is open, taking relative closures in $W$ yields
\[
 W\cap P^*\subseteq\bigcup_{\substack{m<h\\ i_m\le n<m}}P_m.
\]
Since a finite union of relatively closed sets with empty
interior has empty interior, some $P_m$ with $i_m\le n<m<h$
contains a nonempty relatively open subset of $W\cap R$.
Hence some nonempty basic restriction of $R$ lies in $P_m$.
This proves predensity and thus $(M,\PP)$-genericity of $P^*$,
since each such $P_m$ extends a member of $\mathcal D_n\cap M$.

\emph{Bounds.}
In the ground model put
\[
 S_n=\bigcup_{i\leq n}S_n^i,\qquad
 h_{\mathcal T}(n)=\max\{b_i(s):i\leq n,\ s\in 2^{n+1}\}.
\]
Whenever $i=i_m\leq n<m$, the condition $P_m$ forces
$\dot v(n)\in S_n^i$ and $p_{\mathcal G}(s)=p_m(s)=b_i(s)$ for every
$s\in \mathcal T\cap 2^{n+1}$, since $I_i\cap\mathcal T=\emptyset$.
Since $S_n^i\subseteq E_n$ and $|S_n^i|\le n+1$, we have
\[
 S_n\subseteq E_n,\qquad
 |S_n|\le\sum_{i\le n}|S_n^i|\le(n+1)(n+1)=(n+1)^2.
\]
By predensity of the $P_m$ with $i_m\le n<m$, for each $n$ we obtain
\[
 P^*\Vdash\dot v(n)\in S_n\ \land\
 (\forall s\in\mathcal T\cap2^{n+1})\ p_{\mathcal G}(s)\le h_{\mathcal T}(n).
\]

For properness, given any countable $M\prec H(\theta)$
containing $\PP$ and $P$, take the empty tree, $E_n=\{0\}$
and the canonical name for the constant zero function.
These data and the finite decision relation above are definable
from $\PP$ and $P$, so the given $M$ satisfies the requirements
of the construction. For the Laver property use the empty
tree and Lemma~\ref{laver-width}. For the bound on $\mathcal T$
use a constant name and density below each $P$.
\end{proof}

It remains to put the branches under consideration on a
ground-model tree with nowhere dense body. We prove the bound
for a family of branches with few initial segments at each
level, as needed in Section~\ref{conseq}.

\begin{lem}\label{prefix}
Let $W$ be an extension of $V$ by $\PP$, and let $W'$ be $W$ or
a further extension of $W$ by a forcing with the Laver property.
Suppose $A\subseteq 2^\omega$, $A\in W'$, and
$|\{u\res n:u\in A\}|\le n+1$ $(n<\omega)$.
Then there is $g\in\omega^\omega\cap V$ with $F(u)\le g$ for all $u\in A$.
\end{lem}
\begin{proof}
In $W'$ put $A_n=\{u\res n:u\in A\}$. The Laver property over
$W$ gives a sequence $(\mathcal A_n)_n\in W$ such that, for every
$n<\omega$,
$\mathcal A_n\subseteq[2^n]^{\le n+1}$, $|\mathcal A_n|\le n+1$, $A_n\in\mathcal A_n$.
For $W'=W$ take $\mathcal A_n=\{A_n\}$. Apply the Laver property
of $\PP$ over $V$ to the sequence $(\mathcal A_n)_n$ of choices
from the finite sets $[[2^n]^{\le n+1}]^{\le n+1}$, with
widths $n+1$. Obtain $(\mathcal B_n)_n\in V$ with
$\mathcal A_n\in\mathcal B_n\subseteq [[2^n]^{\le n+1}]^{\le n+1}$, $|\mathcal B_n|\le n+1$.
Put $D_n=\bigcup_{\mathcal B\in\mathcal B_n}\bigcup_{B\in\mathcal B}B$.
Then $(D_n)_n\in V$ and
\[
 \begin{gathered}
 A_n\subseteq\bigcup\mathcal A_n\subseteq D_n\subseteq 2^n,\\
 |D_n|\le\sum_{\mathcal B\in\mathcal B_n}\sum_{B\in\mathcal B}|B|
        \le(n+1)^3 .
 \end{gathered}
\]
In $V$ take the tree
$\mathcal T=\{s\in 2^{<\omega}:(\forall n\le |s|)\ s\res n\in D_n\}$.
For each $s\in 2^k$ there is $n>k$ with $2^{n-k}>(n+1)^3$.
Thus some $t\in 2^n\setminus D_n$ extends $s$, and
$t\notin\mathcal T$. Hence $[\mathcal T]$ is nowhere dense. By
Lemma~\ref{fusion}, the bound $p_{\mathcal G}(s)\le h_{\mathcal T}(n)$ for
$s\in\mathcal T\cap 2^{n+1}$ holds in $W$. It still holds in $W'$
since it concerns only finite strings. For every $u\in A$ and
$n<\omega$, we have $u\res n\in A_n\subseteq D_n$, so
$u\in[\mathcal T]$. Define $g\in\omega^\omega\cap V$ by
$g(n)=2\max\{n,h_{\mathcal T}(n)\}+1$. Since
$u\res(n+1)\in\mathcal T\cap2^{n+1}$,
\[
 \begin{aligned}
 F(u)(n)
 &=2\max\{n,p_{\mathcal G}(u\res(n+1))\}+u(n)\\
 &\le 2\max\{n,h_{\mathcal T}(n)\}+1=g(n).
 \end{aligned}
\]
Thus $(\forall u\in A)\ F(u)\le g$.
\end{proof}

Theorem~\ref{main}(2) follows by applying Lemma~\ref{prefix} to $A=\{u\}$.

\section{The second forcing}\label{secondposet}

We seek a compact $K\subseteq\Mon$ satisfying both
\eqref{dominates} and \eqref{slow} of Theorem~\ref{second}.
We shall obtain $K$ by intersecting clopen lower sets in the
compactification $L=\Mon\cup D$. We require each ground-model function $h\in\Mon$
to belong to all but finitely many of these sets. The use of
finite initial segments will allow us to change $h$ on finitely
many coordinates to obtain a point of $K$. At the same time,
the clopen sets must eventually be disjoint from each compact
subset of $D$ in the ground model. This will keep $K$ inside $\Mon$ and will also
give the interval bounds in \eqref{slow}.

Write $\downarrow x=\{y\in L:y\le x\}$. A set $U\subseteq L$ is
lower if $\downarrow x\subseteq U$ whenever $x\in U$. Put
$\Omega=\{e\subseteq D:0<|e|<\omega\}$, $U_e=\bigcup_{t\in e}\downarrow t$.
For $t\in D$ we have $t(k)=\omega$ whenever $k\ge |t|$.
Consequently
$\downarrow t=\{y\in L:(\forall k<|t|)\ y(k)\le t(k)\}$
is clopen, and hence each $U_e$ is clopen and lower.

If $U$ is open and lower and $x\in U\cap\Mon$, then $x\res m\to x$
in $L$. Thus $x\in\downarrow(x\res m)\subseteq U$ for some $m$.
By compactness, every nonempty compact $C\subseteq U\cap\Mon$
satisfies $C\subseteq U_e\subseteq U$ for some $e\in\Omega$.

We use trees whose successors are possible choices of $e$.
We meet both requirements by putting a prescribed finite set
inside $U_e$ while keeping $U_e$ inside a prescribed open lower set.
The countable witness $F$ below restricts the open sets to be
considered. Enlarging $F$ will allow us to thin the tree.

\begin{definition}
A set $A\subseteq\Omega$ is \emph{positive} if there is a nonempty
countable $F\subseteq\Mon$ such that for every nonempty finite
$X\subseteq\Mon$ and every open lower $U\subseteq L$ with
$F\cup X\subseteq U$,
\begin{equation}\label{eq:represent}
                 (\exists e\in A)\qquad X\subseteq U_e\subseteq U.
\end{equation}
\end{definition}
Thus $\Omega$ is positive. If $F$ satisfies the definition for $A$,
so does every countable $F'$ with $F\subseteq F'\subseteq\Mon$.

\begin{lem}\label{add}
The nonpositive sets form a proper ideal $\mathcal I$ on $\Omega$.
Every finite $A\subseteq\Omega$ satisfies $A\in\mathcal I$. Moreover,
\begin{align}
 &\{e\in\Omega:h\notin U_e\}\in\mathcal I
                      &&(h\in\Mon),\label{eq:large}\\
 &\{e\in\Omega:U_e\cap C\ne\emptyset\}\in\mathcal I
                      &&(C\subseteq D\text{ compact}).\label{second-select}
\end{align}
\end{lem}
\begin{proof}
For \eqref{eq:large} take $X=\{h\}$ and $U=L$ in
\eqref{eq:represent}. For \eqref{second-select} put
$\uparrow C=\{y\in L:(\exists x\in C)\ x\le y\}$.
This is the projection of a closed subset of $C\times L$, hence
compact. Since every $x\in C$ takes the value $\omega$ somewhere,
$\uparrow C\subseteq D$. Thus $U=L\setminus\uparrow C$ is open
and lower and contains $\Mon$, whereas every $U_e$ meeting $C$
fails to be contained in $U$. This proves \eqref{second-select}.
If $A\subseteq\Omega$ is finite, apply this to $C=\bigcup A$.
Each $e\in A$ satisfies $\emptyset\ne e\subseteq C\cap U_e$,
so $A$ is nonpositive.

Suppose $F$ satisfies the definition for $A_0\cup A_1$ and
$A_0$ is nonpositive. For each $y\in\Mon$, the set $F\cup\{y\}$
fails the definition for $A_0$. Choose a nonempty finite
$X_y\subseteq\Mon$ and an open lower $V_y\subseteq L$ such that
$F\cup\{y\}\cup X_y\subseteq V_y$, $\nexists e\in A_0\ X_y\subseteq U_e\subseteq V_y$.
Since $\Mon$ is second countable, choose a countable $Y\subseteq\Mon$
with $\Mon\subseteq\bigcup_{y\in Y}V_y$.
Put $F'=F\cup\bigcup_{y\in Y}X_y$.

Given a nonempty finite $X\subseteq\Mon$ and an open lower
$U\supseteq F'\cup X$, take $y\in Y$ with $\max X\in V_y$,
where $(\max X)(n)=\max_{x\in X}x(n)$. Since $V_y$ is lower,
$X\subseteq V_y$. Hence $F\cup X\cup X_y\subseteq U\cap V_y$.
By \eqref{eq:represent} some $e\in A_0\cup A_1$ satisfies
$X\cup X_y\subseteq U_e\subseteq U\cap V_y$.
The choice of $X_y,V_y$ excludes $e\in A_0$. Thus $F'$ satisfies
the definition for $A_1$. Since nonpositivity is inherited by
subsets, this proves the ideal assertion.
\end{proof}

For a fixed $F$, we express the condition in the definition of
positivity by countably many open covers of $\omega^\omega$.
The members of each cover are lower for the pointwise order. Consequently, when thinning
a tree of basic open sets, it will suffice to retain arbitrarily
large immediate successors at each split.

Fix a nonempty countable $F=\{z_r:r<\omega\}\subseteq\Mon$,
allowing repetitions. For
$h\in\omega^\omega$ write $h^+(k)=\max_{l\le k}h(l)$.
For $b,e\in\Omega$ define $O_{b,e}\subseteq\omega^\omega$ by
\begin{equation}\label{eq:lower}
 h\in O_{b,e}\quad\Longleftrightarrow\quad
 \begin{cases}
   \min(t,h^+)\in U_e & (t\in b),\\
   e\subseteq U_b\cup\displaystyle\bigcup_{r<\omega}
                \downarrow(z_r\res h(r)).
 \end{cases}
\end{equation}
Here the minimum is pointwise. If $h'\le h$, then
\[
 (h')^+\le h^+,\qquad
 \min(t,(h')^+)\le\min(t,h^+),\qquad
 z_r\res h(r)\le z_r\res h'(r).
\]
The last inequality holds in $L$, since a shorter initial segment
takes the value $\omega$ on more coordinates. Thus
$\downarrow(z_r\res h(r))\subseteq\downarrow(z_r\res h'(r))$.
Both conditions in \eqref{eq:lower} are preserved when $h$ is
replaced by $h'$, so $O_{b,e}$ is lower.

The first condition is open by continuity and finiteness of $b$.
For the second, for each $t\in e\setminus U_b$ choose $r_t<\omega$
such that $t\le z_{r_t}\res h(r_t)$. If $h'(r_t)=h(r_t)$ for
each of these finitely many indices, the second condition
still holds. Hence $O_{b,e}$ is open.

\begin{claim}\label{claim:positive-cover}
For $A\subseteq\Omega$, the set $F$ satisfies the definition of
positivity for $A$ if and only if $\bigcup_{e\in A}O_{b,e}=\omega^\omega$ for each $b\in\Omega$.
\end{claim}
\begin{proof}
Given $b,h$, apply \eqref{eq:represent} to the nonempty finite set
$X=\{\min(t,h^+):t\in b\}\subseteq U_b\cap\Mon$
and to the open lower set
$U=U_b\cup\bigcup_{r<\omega}\downarrow(z_r\res h(r))$.
We have $X\subseteq U$ and $F\subseteq U$, since
$z_r\le z_r\res h(r)$ with our convention on finite sequences.
By \eqref{eq:represent}, choose $e\in A$ with
$X\subseteq U_e\subseteq U$. These inclusions give $h\in O_{b,e}$.

Conversely, given $X,U$ in the definition, choose $b\in\Omega$ with
$X\subseteq U_b\subseteq U$. For every $r$ choose $h(r)$
such that
$z_r\res h(r)\in U$, $h(r)\ge\max_{x\in X}x(r)$.
Take $e\in A$ with $h\in O_{b,e}$. For every $x\in X$ choose
$t\in b$ with $x\le t$, using $x\in U_b$. For every $n$,
$x(n)\le t(n)$, $x(n)\le h(n)\le h^+(n)$,
and hence $x\le\min(t,h^+)\in U_e$. Since $U_e$ is lower,
$X\subseteq U_e$. By the second line of \eqref{eq:lower} and
the choice of $b,h$, we also have
$e\subseteq U_b\cup\bigcup_{r<\omega}\downarrow(z_r\res h(r)) \subseteq U$.
As $U$ is lower, $U_e\subseteq U$.
\end{proof}

In the proof of Lemma~\ref{pure}, we shall apply the following
lemma to pairs consisting of a function extending a finite
decided part of a name and a point of $D$. The bounds on the
finite projections give the Laver property, and the countable
compact closure of the second coordinates is used for \eqref{slow}.

\begin{lem}\label{slim}
Let $A\subseteq\Omega$ be positive, $c:A\to Z$ a map into a compact zero-dimensional
metric space and $\pi_n:Z\to E_n$ continuous maps to finite discrete
sets. For every sequence $(w(n))_{n<\omega}$ of positive integers with
$w(n)\to\infty$, there is a positive $A'\subseteq A$ such that $C=\overline{c[A']}$ is countable and
$|\pi_n[C]|\le w(n)$ for every $n$.
\end{lem}
\begin{proof}
Choose refining finite clopen partitions of $Z$ of mesh at most
$2^{-m}$, writing $P_m(v)$ for the cell of $v$ at step $m$.
Require that each $\pi_n$ with $w(n)\le m$ be constant on the
cells of the $m$-th partition. At stage $m$, take a finite clopen partition refining a finite
clopen cover of the required mesh, the partitions into fibers of
the finitely many maps $\pi_n$ with $w(n)\le m$ and, if $m>0$,
the preceding partition. Fix an injection $\eta:\omega^{<\omega}\to\omega$ with
$\eta(\emptyset)=0$ and $\eta(s)<\eta(t)$ for $s\subsetneq t$.
For instance, enumerate the sequences in increasing order of
$|s|+\sum_{i<|s|}s(i)$, breaking ties lexicographically, and take
$\eta(s)$ to be the index of $s$ in this enumeration.

Choose $v\in Z$ such that the preimage of every neighborhood of $v$
is positive. Otherwise we could choose an open cover of $Z$
such that $c^{-1}[U]\in\mathcal I$ for every open set $U$ of the cover.
A finite subcover $U_0,\ldots,U_{m-1}$ would give
$A=\bigcup_{j<m}c^{-1}[U_j]\in\mathcal I$. Enumerate $\Omega$
as $(b_j)_j$. Put $A_j=c^{-1}[P_{\eta(\langle j\rangle)}(v)]$ for each $j$.
For each $j$ choose a countable set $F_j$ witnessing positivity
of $A_j$. Then $F=\bigcup_{j<\omega}F_j\subseteq\Mon$ is
countable and witnesses positivity of every $A_j$, since
$F_j\subseteq F$. Using this $F$ for the definition of the
sets $O_{b,e}$, Claim~\ref{claim:positive-cover} gives
$\bigcup_{e\in A_j}O_{b_j,e}=\omega^\omega$ $(j<\omega)$.

For each $j$ construct a tree $T_j\subseteq\omega^{<\omega}$.
Start with $\emptyset\in T_j$. At a node $s$, if there is
$e\in A_j$ with
\[
 \{x\in\omega^\omega:s\subseteq x\}\subseteq O_{b_j,e},
\]
choose one such $e$, denoted by $e_{j,s}$, and make $s$ a leaf.
Otherwise put $s\cat\langle k\rangle\in T_j$ for every $k<\omega$.
The tree is well founded. Indeed, for every $x\in\omega^\omega$
some $O_{b_j,e}$, $e\in A_j$, contains a cylinder about $x$,
so the construction stops along $x$ at or before that prefix.

Assign a point $v_{j,s}\in Z$ to each $s\in T_j$ by
well-founded recursion. At a leaf put $v_{j,s}=c(e_{j,s})$.
At any other node take the limit of a convergent subsequence
of $(v_{j,s\cat\langle k\rangle})_{k<\omega}$. Such a subsequence
exists by compactness. Since $P_{\eta(\langle j\rangle)}(v)$ is
closed, we have $v_{j,s}\in P_{\eta(\langle j\rangle)}(v)$ for
every $s\in T_j$.

We construct a new tree $T\subseteq\omega^{<\omega}$ by retaining
and renumbering nodes from the trees $T_j$. We keep track of the
original node by a function
$\rho:T\setminus\{\emptyset\}\to\omega^{<\omega}$. For a nonempty
$s\in T$, its first entry $j=s(0)$ specifies the original tree
and $\rho(s)\in T_j$ specifies the original node.
Start with the root $\emptyset$ and all children $\langle j\rangle$,
$j<\omega$, in $T$, and put
$v_{\emptyset}=v$, $\rho(\langle j\rangle)=\emptyset$, $v_{\langle j\rangle}=v_{j,\emptyset}$.
In particular, $v_{\langle j\rangle}\in P_{\eta(\langle j\rangle)}(v)$.

Suppose $s\in T\setminus\{\emptyset\}$, $j=s(0)$,
and $\rho(s)$ is not a leaf of $T_j$. We have
$v_s=v_{j,\rho(s)}$. Choose natural numbers $a_{s,k}$ recursively
for $k<\omega$, with $a_{s,k}>a_{s,k-1}$ when $k>0$, such that
$v_{j,\rho(s)\cat\langle a_{s,k}\rangle} \in P_{\eta(s\cat\langle k\rangle)}(v_s)$ $(k<\omega)$.
This is possible because $v_s$ is the limit of a subsequence
of $(v_{j,\rho(s)\cat\langle l\rangle})_{l<\omega}$ and each
$P_{\eta(s\cat\langle k\rangle)}(v_s)$ is an open neighborhood
of $v_s$. For every $k<\omega$ put
$t=s\cat\langle k\rangle$ in $T$ and define
$\rho(t)=\rho(s)\cat\langle a_{s,k}\rangle$, $v_t=v_{j,\rho(t)}$.
If $\rho(s)$ is a leaf of $T_j$, put no children of $s$ in $T$.
For fixed $j$, the function $\rho$ is injective on the nodes $s$
with $s(0)=j$, since $k\mapsto a_{s,k}$ is strictly increasing
at each node. An infinite branch of $T$ starting with $\langle j\rangle$
would give an infinite branch of $T_j$ under $\rho$. Thus $T$
is well founded, and every child $t$ of a node $s$ in $T$
satisfies $v_t\in P_{\eta(t)}(v_s)$.

Put $A'=\{e_{s(0),\rho(s)}:s\text{ is a leaf of }T\}$.
To see that $A'$ is positive, fix $j<\omega$ and $x\in\omega^\omega$.
Starting at $\langle j\rangle$, at every nonterminal node $s$
choose a child $t=s\cat\langle k\rangle$ with
$\rho(t)(|\rho(s)|)=a_{s,k}\ge x(|\rho(s)|)$.
Such a $k$ exists since the sequence $(a_{s,k})_{k<\omega}$ is
strictly increasing. Since $T$ is well founded, this procedure
reaches a leaf $s$.
Let $e=e_{j,\rho(s)}\in A'$
and define
\[
 x'(i)=
 \begin{cases}
   \rho(s)(i),&i<|\rho(s)|,\\
   x(i),&i\ge|\rho(s)|.
 \end{cases}
\]
For every $i<|\rho(s)|$ the chosen child at that coordinate
satisfies $\rho(s)(i)\ge x(i)$. Hence $x\le x'$.
Since $\rho(s)\subseteq x'$, the choice of $e$ at the leaf
$\rho(s)$ gives $x'\in O_{b_j,e}$.
Since $O_{b_j,e}$ is lower, $x\in O_{b_j,e}$.
Claim~\ref{claim:positive-cover} now gives positivity of $A'$.

The set $\{v_s:s\in T\}$ is countable and compact. Indeed, for
every child $t$ of $s$, refinement of the partitions gives
\[
 \{v_r:r\in T,\ t\subseteq r\}\subseteq P_{\eta(t)}(v_s).
\]
For any open neighborhood $U$ of $v_s$, the cells
$P_{\eta(t)}(v_s)$ are contained in $U$ for all but finitely many
children $t$ of $s$, by injectivity of $\eta$ and the mesh bounds.
We prove by well-founded induction that the set of values of the
subtree above each $s$ is compact. Given an open cover of that
set, choose a member $U$ containing $v_s$. Only finitely many
child subtrees have values not all contained in $U$, and the
induction hypothesis gives a finite subcover for each of them.
This proves compactness. In particular, the set of all values
$v_s$, $s\in T$, is compact. Since every $c(e)$ with $e\in A'$
is the value at a leaf, $C\subseteq\{v_s:s\in T\}$.

On any edge from $s$ to $t$ with $\eta(t)\ge w(n)$ we have
$\pi_n(v_t)=\pi_n(v_s)$ by the choice of the partitions.
For each $r\in T$ let $s$ be its longest prefix with $\eta(s)<w(n)$,
which exists since $\eta(\emptyset)=0<w(n)$. Write $s=s_0\subsetneq s_1\subsetneq\cdots\subsetneq s_l=r$ for
the successive nodes from $s$ to $r$. For each $0<i\le l$,
$\eta(s_i)\ge w(n)$ and thus $\pi_n(v_{s_i})=\pi_n(v_{s_{i-1}})$.
Consequently $\pi_n(v_r)=\pi_n(v_s)$. Together with the inclusion
of $C$ in the set of retained values, this gives
\[
 \pi_n[C]\subseteq\{\pi_n(v_s):s\in T,\ \eta(s)<w(n)\},
\]
and injectivity of $\eta$ gives $|\pi_n[C]|\le w(n)$.
\end{proof}

The forcing below is an instance of Laver forcing associated with
a coideal \cite[Sections~1 and~5]{CGH}. We verify the properties
needed for our ideal directly.
Write $se=s\cat\langle e\rangle$ for $s\in\Omega^{<\omega}$ and $e\in\Omega$.

\begin{definition}
The conditions $R\in\QQ$ are the trees
$R\subseteq\Omega^{<\omega}$ with a stem $\sigma\in R$ comparable
with every node, such that $\{e:se\in R\}$ is positive for each
$s\in R$ extending $\sigma$. Order by inclusion, with smaller trees stronger.
An extension with the same stem is \emph{pure}.
\end{definition}
Since positive sets are infinite, the stem is the unique first
splitting node. If $Q\le R$, the stem of $Q$
extends that of $R$. Since $\Omega^{<\omega}$ is countable,
$|\QQ|\le\cc$.

For $s\in R$ extending $\sigma$, put
$R_s=\{t\in R:t\subseteq s\text{ or }s\subseteq t\}$.
Then $R_s$ is a condition with stem $s$. If $B$ is a set of such $s$ meeting every
branch, then $\{R_s:s\in B\}$ is predense below $R$. Indeed, follow
a branch of any stronger tree $Q\le R$. Choose $s\in B$
on that branch and a node $t$ of the branch extending both
$s$ and the stem of $Q$. Then $Q_t\le Q$ and $Q_t\le R_s$.

Let $\mathcal G$ be $\QQ$-generic over $V$, and write
$\sigma_R$ for the stem of $R$. Put
$\vec e=(e_i)_{i<\omega}=\bigcup_{R\in\mathcal G}\sigma_R$.
If $R,R'\in\mathcal G$ then their stems are comparable, since
$R$ and $R'$ have a common extension. For every $i<\omega$,
the conditions with stem of length greater than $i$ are dense,
by restriction at nodes. Thus $\vec e\in\Omega^\omega$, and
$\vec e\res i\in R$ for every $R\in\mathcal G$ and $i<\omega$.
Given $a\in\Omega^\omega\cap V$ and $R\in\QQ$ with
$\sigma_R\subseteq a$, take $e\ne a(|\sigma_R|)$ with
$\sigma_Re\in R$. Then $R_{\sigma_Re}\Vdash e_{|\sigma_R|}\ne a(|\sigma_R|)$.
If $\sigma_R\not\subseteq a$, already $R\Vdash\vec e\ne a$.
Thus $\vec e\notin V$. Fix a bijection $b:\omega\to\Omega$
in $V$. The real $(b^{-1}(e_i))_{i<\omega}$ belongs to $V[\mathcal G]\setminus V$.

The usual pure decision property for Laver forcing associated with
a coideal is stated in \cite[Proposition~1.6(1)]{GNR}. We need a
version that also gives a countable predense family.

\begin{claim}\label{claim:pure-decision}
Let $R\in\QQ$ have stem $\sigma$ and let $\mathcal D$ be a dense subset
of $\{Q\in\QQ:Q\le R\}$. Let $F$ be a nonempty finite set and let
$f:\mathcal D\to F$. There are a pure extension $T\le R$ and a nonempty
countable $\mathcal F\subseteq\mathcal D$ such that $\mathcal F$ is predense
below $T$ and $f$ is constant on $\mathcal F$.
\end{claim}
\begin{proof}
Let $B$ consist of the nodes $s\in R$ with $\sigma\subseteq s$
for which there is a pure extension $T\le R_s$ and a nonempty
countable $\mathcal F\subseteq\mathcal D$ predense below $T$
such that $f$ is constant on $\mathcal F$.

Fix $s\in R$ extending $\sigma$ and suppose
$A=\{e\in\Omega:se\in B\}$ is positive. For each $e\in A$ take
a pure extension $T_e\le R_{se}$, a nonempty countable
$\mathcal F_e\subseteq\mathcal D$ predense below $T_e$, and
$a_e\in F$ with $f[\mathcal F_e]=\{a_e\}$.
Since $F$ is finite, Lemma~\ref{add} gives $a\in F$ such that
$A_a=\{e\in A:a_e=a\}$ is positive. Put
\[
 T=\bigcup_{e\in A_a}T_e,\qquad
 \mathcal F=\bigcup_{e\in A_a}\mathcal F_e.
\]
The stem of $T$ is $s$, and
\[
 \begin{gathered}
 \{e:se\in T\}=A_a,\\
 \{b:tb\in T\}=\{b:tb\in T_e\}
 \quad(e\in A_a,\ t\in T_e,\ se\subseteq t).
 \end{gathered}
\]
All these successor sets are positive, so $T$ is a pure
extension of $R_s$. For $e\in A_a$ we have $T_{se}=T_e$.
The restrictions $T_{se}$ are predense below $T$, since
every branch of $T$ meets this level. Since $\mathcal F_e$
is predense below $T_e$, the union $\mathcal F$ is predense
below $T$.
It is countable and $f[\mathcal F]=\{a\}$. Thus $s\in B$.

If $\sigma\notin B$, put
\[
 T=\{t\in R:t\subseteq\sigma\text{ or }
 (\sigma\subseteq t\text{ and }
 (\forall s\text{ with }\sigma\subseteq s\subseteq t)\ s\notin B)\}.
\]
For every $s\in T$ extending $\sigma$, we have $s\notin B$ and
hence $\{e:se\in B\}\in\mathcal I$ by the preceding implication.
Therefore
$\{e:se\in T\}=\{e:se\in R\}\setminus\{e:se\in B\}$
is positive. Thus $T\in\QQ$ and $T\le R$. Take $T'\le T$ in $\mathcal D$. Its stem $\tau$ is outside $B$. But $T'$ is a pure extension of
$R_\tau$ and the singleton $\{T'\}\subseteq\mathcal D$ is predense
below $T'$, with $f$ constant on it. Thus $\tau\in B$, a
contradiction. Therefore $\sigma\in B$.
\end{proof}

For $y\in K$ in $V[\mathcal G]$, the inclusions $y\in U_{e_i}$ will give $r_i\in e_i$
with $y\le r_i$. The extra conclusion of the following lemma
controls such choices by countable compact sets in the ground
model. We will use countability to choose a single bound and
compactness to apply \eqref{second-select}.

\begin{lem}\label{pure}
The forcing $\QQ$ is proper and has the Laver property.
For every sequence $(r_i)_{i<\omega}\in V[\mathcal G]$ with
$r_i\in e_i$ for each $i$, there is a family
$(Z_s:s\in\Omega^{<\omega})\in V$ of countable compact sets
$Z_s\subseteq L$ such that
\begin{equation}\label{eq:point-compact}
 \bigl|\omega\setminus\{i\in\omega: r_i\in Z_{\vec e\res i}\}\bigr|<\omega.
\end{equation}
\end{lem}
\begin{proof}
We adapt the proof of $(\Leftarrow)$ in
\cite[Theorem~3.5]{GNR}. At each node, pure decision gives a
predense family and two values at each successor. We then apply
Lemma~\ref{slim} to the pairs of values. The first coordinates
give the Laver property and the second give \eqref{eq:point-compact}.

\medskip\noindent
\emph{Fusion.}
Let $R\in\QQ$ have stem $\sigma$. Suppose $R$ forces that
$\dot r_i\in e_i$ for all $i$ and $\dot v\in\prod_n E_n$,
where $(E_n)_n\in V$ is a sequence of nonempty finite sets. Work in $V$ and put
$Y=\prod_n E_n$. Let $M\prec H(\theta)$ be countable, for
$\theta$ regular and sufficiently large, with
$R,\QQ,(E_n)_n,\dot v,(\dot r_i)_i\in M$.
The sets $D,\Omega$ are definable without parameters, and
$\Omega^{<\omega}$ is countable, so $\Omega^{<\omega}\subseteq M$.
The following finite decision relations belong to $M$:
\[
 \begin{gathered}
 \{(Q,t):Q\in\QQ,\ t\in\textstyle\bigcup_{h<\omega}\prod_{n<h}E_n,                 Q\Vdash\dot v\res |t|=t\},\\
 \{(Q,i,r):Q\in\QQ,\ i<\omega,\ r\in D,                 Q\Vdash\dot r_i=r\}.
 \end{gathered}
\]
They are definable in $H(\theta)$ from the stated parameters
using the forcing relation for the names, for sufficiently large
regular $\theta$.
Enumerate $\{\mathcal D\in M:\mathcal D\subseteq\QQ\text{ is dense}\}$
as $(\mathcal D_l)_l$.

Fix an injection $j:\{s\in R:\sigma\subseteq s\}\to\omega$
with $j(\sigma)=0$ and $j(s)<j(t)$ for
$\sigma\subseteq s\subsetneq t$. Such an injection exists: enumerate
the nodes extending $\sigma$ in increasing order of
$|s|-|\sigma|+\sum_{|\sigma|\le i<|s|}b^{-1}(s(i))$,
breaking ties by the lexicographic order of the sequences of
integers $b^{-1}(s(i))$, $|\sigma|\le i<|s|$.

At each retained node $s$ we have a condition $Q_s\in M$
with stem $s$, starting with $Q_\sigma=R$. Write $i=|s|$ and
$l=i-|\sigma|$. For each child $se\in Q_s$, put
\[
 \begin{split}
 \mathcal D_{se}=\{Q\in\mathcal D_l: &Q\le (Q_s)_{se},
 \ (\exists t\in\textstyle\prod_{n<j(se)}E_n)(\exists r\in e)\\
 &Q\Vdash\dot v\res j(se)=t\text{ and }Q\Vdash\dot r_i=r\}.
 \end{split}
\]
The set $\mathcal D_{se}$ is dense below $(Q_s)_{se}$: first
decide the two values and then extend into $\mathcal D_l$.
Since $(Q_s)_{se}\Vdash\dot r_i\in e$, define the function
$f:\mathcal D_{se}\to(\prod_{n<j(se)}E_n)\times e$ by
\[
 f(Q)=(t,r)\iff
 Q\Vdash\dot v\res j(se)=t\text{ and }Q\Vdash\dot r_i=r .
\]
The range is finite, with at most $|e|\prod_{n<j(se)}|E_n|$
elements. Since $se,j(se)\in M$, both $\mathcal D_{se}$ and
$f$ belong to $M$ by the finite decision relations above.

Apply Claim~\ref{claim:pure-decision} to $f$. By elementarity
choose a pure extension $Q_{se}\in M$ of $(Q_s)_{se}$ and a
nonempty countable $\mathcal F_{se}\in M$ contained in
$\mathcal D_{se}$ and predense below $Q_{se}$, with
$f[\mathcal F_{se}]=\{(t_{se},r_{se})\}$. Since $\mathcal F_{se}$
is countable and belongs to $M$, there is a surjection
$\omega\to\mathcal F_{se}$ in $M$. Thus
$\mathcal F_{se}\subseteq\mathcal D_l\cap M$. By predensity,
\[
 Q_{se}\Vdash\dot v\res j(se)=t_{se}
                 \ \text{ and }\ \dot r_i=r_{se}.
\]

For each $e$ with $se\in Q_s$, choose $x_{se}\in Y$ with
$x_{se}\res j(se)=t_{se}$. Apply Lemma~\ref{slim} to the positive
set $\{e:se\in Q_s\}$ with
\[
 e\longmapsto(x_{se},r_{se})\in Y\times L,\qquad
 \pi_n(x,r)=x(n),\qquad w(n)=n+1 .
\]
Let $A_s$ be the resulting positive set of successors, and put
$C_s=\overline{\{(x_{se},r_{se}):e\in A_s\}}$. By
Lemma~\ref{slim}, $C_s$ is countable and compact, and
\[
 |\{x_{se}(n):e\in A_s\}|\le |\pi_n[C_s]|\le n+1
 \quad(n<\omega).
\]
Put $Z_s=\{r\in L:(\exists x\in Y)\ (x,r)\in C_s\}$.
It is countable and compact as the image of $C_s$ under the
second-coordinate projection, and $r_{se}\in Z_s$ for each $e\in A_s$.
Retain precisely the children $se$ with $e\in A_s$ and continue
with the trees $Q_{se}$ at those children.

Let $T$ consist of the retained nodes and their prefixes. At each
retained $s$ the successor set is $A_s$ and $T_{se}\subseteq Q_{se}$
for $e\in A_s$, since all subsequent choices above $se$ are made in
subtrees of $Q_{se}$. Thus $T\in\QQ$ and $T\le R$.

\medskip\noindent
\emph{Properness.}
Fix $l<\omega$. For each $se\in T$ with $|s|=|\sigma|+l$,
the family $\mathcal F_{se}\subseteq\mathcal D_l\cap M$ is
predense below $Q_{se}$ and hence below $T_{se}$. Since
\[
 \{T_{se}:se\in T,\ |s|=|\sigma|+l\}
\]
is predense below $T$, the family $\mathcal D_l\cap M$ is
predense below $T$. This holds for every $l<\omega$, proving
$(M,\QQ)$-genericity of $T$.
For an arbitrary countable $M\prec H(\theta)$ containing $R,\QQ$,
choose an enumeration of $D$ in $M$. Take $E_n=\{0\}$,
$\dot v$ the canonical name for the constant zero function, and
$\dot r_i$ the name for the first element of $e_i$ in that
enumeration. These parameters can be chosen in $M$ from
$\QQ$ and the enumeration, so the construction applies to
this $M$.

\medskip\noindent
\emph{The Laver property.}
For each $n$ put
\[
 S_n=\{x_{se}(n):\sigma\subseteq s,\ se\in T,\ j(s)\le n<j(se)\}.
\]
Along each branch of $T$ the indices $j(s)$ increase strictly
from zero. Thus each branch has a unique edge $(s,se)$ with
$j(s)\le n<j(se)$, so the corresponding restrictions $T_{se}$
are predense below $T$. Each
such $T_{se}$ forces $\dot v(n)=t_{se}(n)=x_{se}(n)\in S_n$.
Consequently $T\Vdash\dot v(n)\in S_n$ for every $n<\omega$.
By injectivity of $j$ and the bounds for $A_s$,
\[
 \begin{aligned}
 |S_n|&\le
 \sum_{\substack{s\in T,\ \sigma\subseteq s\\ j(s)\le n}}
         |\{x_{se}(n):e\in A_s,\ n<j(se)\}|\\
 &\le (n+1)(n+1)=(n+1)^2 .
 \end{aligned}
\]
This suffices by Lemma~\ref{laver-width}.

\medskip\noindent
\emph{The countable compact sets.}
Set $Z_s=\emptyset$ at unused nodes. For $i\ge|\sigma|$ and
$se\in T$ with $|s|=i$,
\[
 T_{se}\Vdash\dot r_i=r_{se}\in Z_s=Z_{\vec e\res i}.
\]
By predensity at that level, $T\Vdash\dot r_i\in Z_{\vec e\res i}$.
For this assertion we can take $\dot v$ constant. Since we can
start below any condition forcing $\dot r_i\in e_i$ for all $i$,
\eqref{eq:point-compact} follows by density.
\end{proof}

\begin{proof}[Proof of Theorem~\ref{second}]
Write $W=V[\mathcal G]$. We first show that the generic sequence
eventually avoids the following families of sets in the ideal. For every family
$(B_s:s\in\Omega^{<\omega})\in V$ with $B_s\in\mathcal I$ for
every $s\in\Omega^{<\omega}$,
\begin{equation}\label{eq:avoid}
 \bigl|\omega\setminus\{i\in\omega: e_i\notin B_{\vec e\res i}\}\bigr|<\omega.
\end{equation}
Indeed, given $R\in\QQ$ with stem $\sigma$, construct a subtree
$T\subseteq R$ with the same stem by retaining, for each retained
$s$ extending $\sigma$, precisely the successors
$\{e:se\in T\}=\{e:se\in R\}\setminus B_s$.
Since $B_s\in\mathcal I$, each such successor set is positive.
Thus $T\in\QQ$ and
$T\Vdash(\forall i\ge|\sigma|)\ e_i\notin B_{\vec e\res i}$.
Density proves \eqref{eq:avoid}.

In $W$ and each further extension, interpret the same sequence of
clopen sets in the corresponding space $L$ and put
\begin{equation}\label{eq:second-compact}
                    K=\bigcap_{i<\omega} U_{e_i}.
\end{equation}
The set $K$ is closed in $L$ and contains $0^\omega$. In $V$,
for each $k$, the set $C_k=\{x\in L:x(k)=\omega\}$ is a compact subset
of $D$. By \eqref{second-select} and \eqref{eq:avoid}, eventually
$U_{e_i}\cap C_k=\emptyset$. Indeed,
\[
 U_e\cap C_k=\emptyset
 \quad\Longleftrightarrow\quad
 (\forall t\in e)\ |t|>k,
\]
since $e\subseteq U_e$ and every point of $U_e$ is below some
$t\in e$. The right side is absolute, so $K$ misses every $C_k$
even in further extensions. As $D=\bigcup_k C_k$, this proves
compactness of $K$ as a subset of $\Mon$.

\medskip\noindent
\emph{Domination.}
Given $g\in\omega^\omega\cap V$, put $h(n)=\max_{k\le n}g(k)$.
By \eqref{eq:large} and \eqref{eq:avoid}, $h\in U_{e_i}$ for all
but finitely many $i$. Choose $N<\omega$ with $N\ge |t|$ for every $t\in e_i$
at each exceptional $i$. Set
\[
 y(k)=\begin{cases}0,&k<N,\\ h(k),&k\ge N.\end{cases}
\]
Then $y$ is nondecreasing and $y\le h$. At each exceptional
$i$ and for every $t\in e_i$, we have $y(k)=0\le t(k)$ for
$k<N$, and $y(k)\le\omega=t(k)$ for $k\ge N\ge |t|$.
Hence $y\in U_{e_i}$. At all other $i$ we have $h\in U_{e_i}$
and use the fact that $U_{e_i}$ is lower.
Thus $y\in K$ and $g\ls y$, proving \eqref{dominates}.

\medskip\noindent
\emph{Interval bounds for choices in $W$.}
Suppose $(r_i)_i\in W$ and $r_i\in e_i$ for each $i$. We show
that some $a\in\Mon\cap V$, $a\ge\id$, satisfies, for every
$q\in\omega^\omega\cap V$ with $q\ge\id$,
\begin{equation}\label{eq:single}
 \bigl|\omega\setminus\{i\in\omega: (\exists n\ge i)
 (\forall k\in[n,q(n)])\ r_i(k)\le a(k)\}\bigr|<\omega.
\end{equation}
Take $(Z_s)_s\in V$ from Lemma~\ref{pure}. In $V$ enumerate
$\{\id\}\cup\bigcup_s(Z_s\cap\Mon)$ as $(z_j)_j$, starting with
$\id$ and allowing repetitions. Put $a(k)=\max_{j\le k}z_j(k)$.
The functions $z_j$ are nondecreasing, so $a\in\Mon$, and
$z_0=\id$ gives $a\ge\id$. Also $z_j(k)\le a(k)$ for $k\ge j$.
Fix $q\in\omega^\omega\cap V$ with $q\ge\id$. In $V$ put
\[
  O_i=\bigcup_{n\ge i}\{x\in L:(\forall k\in[n,q(n)])\ x(k)\le a(k)\}.
\]
Each $O_i$ is open and contains every $z_j$, as witnessed by
$n=\max\{i,j\}$. Thus $Z_s\setminus O_{|s|}$ is compact and
contained in $D$. By \eqref{second-select},
\[
 B_s=\{e\in\Omega:U_e\cap(Z_s\setminus O_{|s|})\ne\emptyset\}
       \in\mathcal I .
\]
By \eqref{eq:avoid}, $U_{e_i}\cap(Z_{\vec e\res i}\setminus O_i)
=\emptyset$ for all but finitely many $i$. Combining this with
\eqref{eq:point-compact} and $r_i\in e_i\subseteq U_{e_i}$ gives,
for all but finitely many $i$,
\[
 r_i\in Z_{\vec e\res i}\cap U_{e_i}\subseteq O_i .
\]
This proves \eqref{eq:single}. The choice of $a$ preceded that of $q$.

\medskip\noindent
\emph{Passage to further extensions.}
In any extension $W'$ of $W$ by a forcing with the Laver property,
possibly trivial, let $y\in K$ and choose $t_i\in e_i$ with
$y\le t_i$. We use the block argument in \cite[Lemma~4.4 of the preprint]{BrendleKhomskii}.
In $W$, partition $\omega$ into successive blocks $I_j$ of size
$j+1$. By the Laver property there is a sequence $(A_j)_j\in W$ with
\[
 (t_i)_{i\in I_j}\in A_j\subseteq\prod_{i\in I_j}e_i,
 \qquad |A_j|\le j+1 .
\]
In $W$, choose injections $\varphi_j:A_j\to I_j$ and put
$r_{\varphi_j(v)}=v(\varphi_j(v))$ for $v\in A_j$, choosing
$r_i\in e_i$ at the remaining coordinates. For each $j$,
$v=(t_i)_{i\in I_j}$ belongs to $A_j$ and gives
$r_i=t_i$ at $i=\varphi_j(v)$. Thus $(r_i)_i\in W$ satisfies
\[
 \sup\{i\in\omega:r_i=t_i\}=\omega .
\]

Take $a$ from \eqref{eq:single} for $(r_i)_i$ in $W$.
The real $a\in V$ is independent of the choice of $q$.
For each $q\in\omega^\omega\cap V$ with $q\ge\id$, the assertion
\eqref{eq:single} for these fixed parameters is absolute between
$W$ and $W'$. For this $q$, only finitely many $i$ fail the interval
bound in \eqref{eq:single}, while $r_i=t_i$ for infinitely many $i$.
Hence
\[
 \sup\{i\in\omega:r_i=t_i,\ (\exists n\ge i)
 (\forall k\in[n,q(n)])\ r_i(k)\le a(k)\}=\omega .
\]
For each such $i$, take a corresponding $n\ge i$. Then
\[
 (\forall k\in[n,q(n)])\quad y(k)\le t_i(k)=r_i(k)\le a(k).
\]
Since the indices $i$ are unbounded, so are the resulting $n$.
It follows that $\slow(y,a,q)$ holds for every such $q$, with the
same real $a$. This proves \eqref{slow}.
\end{proof}

\Needspace{9\baselineskip}
\section{Consequences}\label{conseq}

\subsection{Independence and Michael sequences}
\begin{prop}\label{positive}
If $\bb=\aleph_1$, in particular under $\mathsf{CH}$, there is
a regular $T_1$ Michael space.
\end{prop}
\begin{proof}
By van Douwen \cite[Theorem~10.2 and Remark~10.5]{vanDouwen}
there is an uncountable Lindelöf subspace of the Michael line
containing the rationals. It is regular and $T_1$, and its product
with the irrationals is not normal \cite[Example~3.2(a),(c)]{Michael71}.
The product is regular, so it cannot be Lindelöf.
\end{proof}

\begin{cor}\label{independence}
If $\mathsf{ZFC}$ is consistent, the existence of a Michael space
is independent of $\mathsf{ZFC}$, with or without the requirement
that the space be regular and $T_1$.
\end{cor}
\begin{proof}
By the relative consistency of $\mathsf{CH}$ we may start with
$\mathsf{ZFC}+\mathsf{CH}$. Proposition~\ref{positive} gives a
regular $T_1$ Michael space under $\mathsf{CH}$.
Theorem~\ref{headline} forces nonexistence
even without separation axioms.
\end{proof}

In particular, $\bb=\dd$ does not imply the existence of a Michael
space, answering \cite[Question~7.2]{Jones} in the negative.
In fact the two models used above both satisfy $\bb=\dd=\cc$.

We use the increasing form of Moore's definition, taking complements
in his compactification \cite[Definition~1.1]{Moore}.
A \emph{$\theta$-Michael sequence} is a strictly increasing family
$(Y_\alpha:\alpha\le\theta)$ of subsets of $\omega^\omega$ with
$Y_\theta=\omega^\omega$ such that, for every compact $C\subseteq\omega^\omega$,
the least $\alpha$ with $C\subseteq Y_\alpha$ has at most countable
cofinality.

\begin{cor}\label{cor:sequences}
In the model of Theorem~\ref{headline} there is no $\theta$-Michael
sequence for any $\theta$ of uncountable cofinality.
\end{cor}
\begin{proof}
Such a sequence yields a Michael space by
\cite[Corollary~1.4]{Moore}.
\end{proof}

A $\theta$-Michael sequence is \emph{reduced} if, for every analytic
$A\subseteq\omega^\omega$, the least $\alpha$ with $A\subseteq Y_\alpha$
is either $\theta$ or of at most countable cofinality.
Under $\bb=\dd=\aleph_2$, a Michael space exists if and only if
there is a reduced $\omega_2$-Michael sequence.
Indeed, let $X$ be a Michael space and fix an open cover of
$X\times\omega^\omega$ with no countable subcover.
By Lemma~\ref{cover}(2) every such cover has size at least $\aleph_2$.
For each $d$ in a dominating family of size $\aleph_2$, choose
countably many members covering $X\times\{z\in\omega^\omega:z\ls d\}$ by Lemma~\ref{cover}(1).
Together they cover the product and still admit no countable subcover.
Thus $L(X\times\omega^\omega)=\aleph_2$ in Moore's notation,
where $L$ denotes the least size of an open cover with no countable
subcover. By \cite[Theorem~1.2]{Moore} there is a reduced
$\omega_2$-Michael sequence.
The converse follows as in Corollary~\ref{cor:sequences}.

\subsection{Productively Lindelöf spaces and selection principles}\label{sec:selection}

In this subsection spaces are regular Hausdorff. Write $B=\omega^\omega$.
A space $X$ is \emph{productively Lindelöf} if $X\times Y$ is Lindelöf
for every Lindelöf space $Y$, and similarly for other properties.
In the model of Theorem~\ref{headline}, $B$ is productively Lindelöf.
This observation settles several questions about products with
Menger and Hurewicz spaces.

Recall that $X$ is \emph{Menger} if for every sequence of open covers
$\mathcal U_n$ of $X$ there are finite $\mathcal V_n\subseteq\mathcal U_n$
such that each point belongs to $\bigcup\mathcal V_n$ for some $n$.
Requiring this for all but finitely many $n$ gives the \emph{Hurewicz}
property. For $B$, take the covers $\{U_{n,m}:m<\omega\}$, where
$U_{n,m}=\{f\in B:f(n)\le m\}$. Given finite selections, choose $f(n)$
larger than every index selected at stage $n$. Thus $B$ is not Menger.

Two questions arise. Which covering properties follow from productive
Lindelöfness? Which properties of $X$ suffice to make $B\times X$
Lindelöf? The answers below are reversed when we pass from a model
of $\mathsf{CH}$ to the extension of Theorem~\ref{headline}.

\Needspace{12\baselineskip}
\begin{cor}\label{cor:selection}
Assuming the consistency of $\mathsf{ZFC}$, each of the following
assertions is independent of $\mathsf{ZFC}+(\bb=\dd=\cc)$.
\begin{enumerate}
\renewcommand{\labelenumi}{(\arabic{enumi})}
\item Every productively Lindelöf space is Menger.
\item Every productively Lindelöf space is Hurewicz.
\item Every productively Lindelöf metrizable space is $\sigma$-compact.
\item $B\times X$ is Lindelöf for every Menger space $X$.
\item $B\times X$ is Lindelöf for every Hurewicz space $X$.
\end{enumerate}
Assertions (1) and (2) remain independent for metrizable spaces.
Assertions (1)--(3) remain independent for completely metrizable spaces.
\end{cor}

\begin{proof}
For (1)--(3) see Tall \cite[Problems~3.4, 3.7 and 3.8]{TallSurvey}
and the question of Aurichi and Tall in \cite[Problem~35]{TallSlides}.
In fact, (1) is equivalent to the existence of a regular Michael
space. By Repov\v{s} and Zdomskyy \cite[Proposition~3.1]{RepovsZdomskyy},
the existence of such a space implies (1). More precisely, for
\emph{each} regular Michael space $M$ and each Lindelöf space $X$
which is not Menger, $M\times X$ fails to be Lindelöf
\cite[end of Section~2]{TallTsaban}.
Conversely, (1) applied to $B$ shows that $B$ cannot be productively
Lindelöf. The same argument proves the equivalence when (1) is
restricted to metrizable or even completely metrizable spaces
\cite[Theorem~3.9]{TallSurvey}, \cite[Theorem~16]{AurichiTall}.

In the model of Theorem~\ref{headline}, $B$ itself refutes (1)--(3),
since every $\sigma$-compact space is Hurewicz.
As Tall \cite[Lemma~1.2]{TallD} notes, the proof of (3) under
$\mathsf{CH}$ is implicit in Michael \cite{Michael71}.
To deduce (3) from Alster \cite[Proposition~1]{Alster87}, embed the
metrizable Lindelöf space in the Hilbert cube and take the projection
onto all coordinates.
Under $\mathsf{CH}$, Tall \cite[Theorems~3.1 and~3.3]{TallD} showed
that all finite powers of a productively Lindelöf space are Menger
and even Hurewicz. Our model shows that neither conclusion
follows in $\mathsf{ZFC}$, even for the first power of a completely
metrizable space \cite[cf.\ Problem~3]{TallD}.

Tall and Tsaban raised (4) and gave a negative answer under
$\bb=\aleph_1$ \cite[after Example~4.1 and Theorem~4.6]{TallTsaban}.
Their example is a regular Michael space which is a $\gamma$-space,
so all its finite powers are Hurewicz
\cite[after Definition~4.2]{TallTsaban}. It therefore also refutes
(5), asked by Tall \cite[Problem~4]{TallNote}.
Thus (4) and (5) fail under $\mathsf{CH}$. They hold in the
model of Theorem~\ref{headline}, since every Menger space is Lindelöf.
In both models $\bb=\dd=\cc$.
\end{proof}

The same comparison works for the assertions that every productively
Lindelöf space is productively Menger, or productively Hurewicz.
Both hold under $\dd=\aleph_1$ by Szewczak and Tsaban
\cite[Theorem~3.13]{SzewczakTsaban}. In our model it suffices to
take the product of $B$ with a singleton.

\paragraph{Analytic spaces.}
Every nonempty analytic space $A$ is, by definition, a continuous
image of $B$. Thus $Y\times A$ is a continuous image of $Y\times B$
for every $Y$. In our model every analytic space is therefore
productively Lindelöf.
In particular, the product of a regular Hausdorff Lindelöf space
with any Polish space is normal, being regular and Lindelöf.
If $A$ is analytic and not $\sigma$-compact, then $A$ also contains
a closed copy of $B$ by Arhangel'ski\u{\i}
\cite[Theorem~1]{Arhangelskii}. For such an $A$ and any Lindelöf space $Y$, the product
$Y\times B$ is homeomorphic to a closed subspace of $Y\times A$.
Since Lindelöfness passes to closed subspaces and continuous images,
we obtain the following equivalence in $\mathsf{ZFC}$.
\[
  Y\times A\text{ is Lindelöf}\quad\Longleftrightarrow\quad
  Y\times B\text{ is Lindelöf}.
\]
Consequently, if there is a regular Michael space, the productively
Lindelöf analytic spaces are precisely the $\sigma$-compact ones
\cite[Theorem~5.1]{TallTsaban}. See also the correction in
\cite[Section~2]{TallTokgoz}.

\paragraph{Alster spaces and indestructibility.}
A space is \emph{Alster} if every cover by $G_\delta$ sets such that
each compact subset lies in some member has a countable subcover.
Every Alster space is productively Lindelöf
\cite[Theorem~1.4]{TallSurvey} and Menger
\cite[Theorem~4]{AurichiTall}. In our model $B$ is productively
Lindelöf and fails to be Alster. This gives a consistent separation
of the two classes, as asked in \cite[Section~7, question~1]{BarrKennisonRaphael},
\cite[Problem~1.5]{TallSurvey} and \cite[Section~3, item~2]{AurichiTall}.

Call a property \emph{indestructible} if it is preserved by every
countably closed forcing. The countable base of $B$ makes it
indestructibly Lindelöf. A metrizable space is indestructibly
productively Lindelöf exactly when it is $\sigma$-compact
\cite[Theorem~7]{AurichiTall}. Thus $B$ also gives a consistent
negative answer to the question of Aurichi and Tall
\cite[Section~3, item~3]{AurichiTall} whether every indestructibly
Lindelöf, productively Lindelöf space is indestructibly productively
Lindelöf. Under $\mathsf{CH}$, both questions have positive answers for
metrizable spaces, since every productively Lindelöf metrizable
space is $\sigma$-compact (see the proof of Corollary~\ref{cor:selection}(3)). For completely metrizable spaces
the existence of a regular Michael space suffices
\cite[Theorems~7 and~16]{AurichiTall}.

Finally, if there is a regular Michael space, every productively
Lindelöf space is Menger and hence a $D$-space
\cite[Corollary~2.7]{Aurichi}. The space $B$ itself is a $D$-space
\cite[remark following Corollary~2.7]{Aurichi}.
Thus our example leaves open Tall's question whether every productively
Lindelöf space is a $D$-space \cite[Problem~2.6]{TallSurvey}.

\subsection{Miller's compact set and bounds along the scale}
Miller \cite[Theorem~1 and its proof]{MillerCompact} obtained a
compact set with the next two properties by a ccc forcing over a
suitably chosen model. He left open whether the same conclusion
holds over an arbitrary ground model \cite[after Theorem~1]{MillerCompact}.
We show that it does, using a proper forcing with the Laver property.
Miller's Proposition~4 rules out countable forcing.

\begin{cor}[A version of Miller's theorem over arbitrary ground models]\label{cor:miller-compact}
Let $\mathcal G$ be $\PP$-generic over an arbitrary ground model
$V$, where $\PP$ is the forcing of Theorem~\ref{main}.
In $V[\mathcal G]$ and in every further extension by a forcing with
the Laver property, put $F=F_{p_{\mathcal G}}$ and $T=F[2^\omega]$,
with $2^\omega$ computed in the corresponding extension.
Then $T$ is compact and the following hold.
\begin{enumerate}
\item For each $y\in T$ there is $g\in\omega^\omega\cap V$ such that $y\le g$.
\item For each $g\in\omega^\omega\cap V$ there is $y\in T$ such that $y\not\ls g$.
\end{enumerate}
\end{cor}
\begin{proof}
Let $W$ be either $V[\mathcal G]$ or a further extension of
$V[\mathcal G]$ by a forcing with the Laver property.
Compactness of $T$ follows from the continuity of $F$,
and (1) follows from Theorem~\ref{main}(2).
For (2), fix $g\in\omega^\omega\cap V$. For each $N<\omega$,
put $O_{g,N}=\{u\in2^\omega:(\exists n\ge N)\ F(u)(n)>g(n)\}$,
with $2^\omega$ computed in $W$. Each $O_{g,N}$ is open by the
continuity of $F$.

Fix $N<\omega$. To prove that $O_{g,N}$ is dense, work first in
$V$. Fix $P\in\PP$ and $t\in2^{<\omega}$. By $\Phi_{(t)}(P)$,
there are $b\in\mathcal X$ and $r\in2^{<\omega}$ ending in $1$,
$t\subseteq r$, such that $\{x\in\Mon:b_{(r)}[(x)]\in P\}$ is
unbounded for $\ls$. Choose $x$ in this set with $x\not\ls g$ and
$n\ge\max\{N,|r|\}$ with $x(n)>g(n)$. Put
$p=b_{(r)}[(x)]$, $s=(r\cat0^\omega)\res(n+1)$.
Then $p\in P$, $t\subseteq s$ and $p(s)=x(n)$.
Put $P'=P\cap[p]_{n+1}$. We have $P'\in\PP$, $P'\le P$ and
$\{p'(s):p'\in P'\}=\{x(n)\}$, where $x(n)>g(n)$.

Thus, by density, in $V[\mathcal G]$ for each $t\in2^{<\omega}$
there are $n\ge N$, $s\in2^{n+1}$ such that $t\subseteq s$ and
$p_{\mathcal G}(s)>g(n)$. These relations also hold in $W$.
For every $u\in[s]$ in $W$, we have
\[
 F(u)(n)=2\max\{n,p_{\mathcal G}(s)\}+u(n)\ge p_{\mathcal G}(s)>g(n).
\]
Since $n\ge N$, we have $[s]\subseteq[t]\cap O_{g,N}$. Thus
$O_{g,N}$ is dense in $W$.

By the Baire category theorem in $W$, choose
$u\in\bigcap_{N<\omega}O_{g,N}$. Then $y=F(u)\in T$ satisfies
$g(n)<y(n)$ for infinitely many $n$, so $y\not\ls g$.
\end{proof}
Replacing the bound $g$ in Corollary~\ref{cor:miller-compact}(1)
with $g+1$ gives condition (a) of \cite[Theorem~1]{MillerCompact},
and Corollary~\ref{cor:miller-compact}(2) is condition (b).
The forcing $\PP$ is proper, hence preserves $\omega_1^V$.
If $V\models\mathsf{CH}$, then $|\PP|\le\aleph_1$ in $V$,
so $\PP$ is $\aleph_2$-cc and preserves all cardinals.

\Needspace{10\baselineskip}
\begin{prop}\label{prop:bounds}
Let $\mathcal G$ be $\PP$-generic over $V$, and let $W$ be
$V[\mathcal G]$ or any further extension by a forcing with the
Laver property. In $W$ put $F=F_{p_{\mathcal G}}$ and $T=F[2^\omega]$.
Then the sets $\{y\in T:y\le g\}$, $g\in\omega^\omega\cap V$,
form a cover of $T$ by closed nowhere dense sets.
Moreover, the pointwise maximum $h(n)=\max_{y\in T}y(n)$ belongs
to $V[\mathcal G]$ and satisfies
\begin{enumerate}
\item $h\not\ls g$ for every $g\in\omega^\omega\cap V$,
\item for every infinite $A\subseteq\omega$ there is a
$g\in\omega^\omega\cap V$ such that $h(n)<g(n)$ for infinitely
many $n\in A$.
\end{enumerate}
\end{prop}
\begin{proof}
By Corollary~\ref{cor:miller-compact}(1),
\[
 T=\bigcup_{g\in\omega^\omega\cap V}\{y\in T:y\le g\}.
\]
For each $g\in\omega^\omega\cap V$, the set $\{y\in T:y\le g\}$
is closed in $T$. Its complement in $T$ equals $F[O_{g,0}]$,
where $O_{g,0}=\{u\in2^\omega:(\exists n<\omega)\ F(u)(n)>g(n)\}$.
By the proof of Corollary~\ref{cor:miller-compact}, $O_{g,0}$
is dense open in $2^\omega$. Since $F$ is a homeomorphism onto
$T$, the complement is dense open in $T$. Thus $\{y\in T:y\le g\}$
is nowhere dense in $T$.

By the definition of $F=F_{p_{\mathcal G}}$,
$h(n)=\max\{2\max\{n,p_{\mathcal G}(s)\}+s(n):s\in2^{n+1}\}$.
This is a maximum over a finite set and depends only on
$p_{\mathcal G}$, so $h\in V[\mathcal G]$. For each
$g\in\omega^\omega\cap V$, Corollary~\ref{cor:miller-compact}(2)
gives $y\in T$ with $y\not\ls g$. As $y\le h$, we have
$h\not\ls g$. This proves (1).

Fix an infinite $A\subseteq\omega$, $A\in W$. For $n\in A$, choose
$u_n\in2^\omega$ with $F(u_n)(n)=h(n)$. By compactness choose
$u\in2^\omega$ and strictly increasing $n_j\in A$ with
$u_{n_j}\res j=u\res j$. For every $i$,
$\{u_{n_j}\res i:j<\omega\} \subseteq\{u_{n_j}\res i:j<i\}\cup\{u\res i\}$, $|\{u_{n_j}\res i:j<\omega\}|\le i+1$.
By Lemma~\ref{prefix} there is $g\in\omega^\omega\cap V$ with
$h(n_j)=F(u_{n_j})(n_j)\le g(n_j)<(g+1)(n_j)$ $(j<\omega)$.
This proves (2).
\end{proof}

The cover in Proposition~\ref{prop:bounds} can be compared with
Todor\v cevi\'c's example \cite[Theorem~3.1]{Moore}, where the
pointwise bounds come from a suitable family in a single model.

\paragraph{A stronger condition.}
Miller \cite[after Theorem~1]{MillerCompact} also left open whether
one can retain (a) and strengthen (b) by requiring that every old
real be eventually strictly below some member of the compact set.
Our $T$ cannot witness this.
Apply Proposition~\ref{prop:bounds}(2) to $A=\omega$ to obtain
an old $g\not\ls h$. Then $g\not\ls y$ for every $y\in T$.
This argument does not decide whether another compact set can do so.

\begin{prop}\label{prop:scale}
In the extension of Theorem~\ref{headline}, set
$Y_\alpha=\bigcup_{\xi<\alpha}\{z\in\omega^\omega:z\ls d_\xi\}$ for $\alpha\le\omega_2$.
At every stage $\delta$ of cofinality $\omega_1$ where the generic
chooses $\PP$, some compact set is contained in $Y_\delta$ and
in no earlier $Y_\alpha$.
\end{prop}
\begin{proof}
Use the compact set $T$ of Corollary~\ref{cor:miller-compact}
over $V[G_\delta]$, interpreted in the final extension. The tail
after stage $\delta$ has the Laver property. By part (1) of the
corollary and the domination of $R_\delta$ by $(d_i:i<\delta)$,
we have $T\subseteq Y_\delta$. For $\alpha<\delta$ we have
$Y_\alpha\subseteq\{z\in\omega^\omega:z\ls d_\alpha\}$ and $d_\alpha\in R_\delta$.
Part (2) gives a point of $T$ outside $\{z\in\omega^\omega:z\ls d_\alpha\}$.
\end{proof}

This explains directly why the candidate in \cite[Section~3]{Jones}
fails for our scale. The preprint proposes a dichotomy for countable
support iterations of Laver forcing \cite[Theorem~1.2]{Jones}
and a sufficient condition on scales \cite[Theorem~1.3]{Jones}.
At each $\delta$ as above the real $h$ from
Proposition~\ref{prop:bounds} violates that condition. It is below
no earlier $d_\xi$ in the eventual order. On any infinite $A$,
some $g\in R_\delta$ exceeds $h$ infinitely often, hence so does
some $d_\xi$, $\xi<\delta$. This comparison uses only the stated
condition on scales.

\Needspace{11\baselineskip}
\subsection{What further forcing preserves}
Adding a Cohen real distinguishes the two compact sets.

\begin{prop}\label{prop:tails}
\leavevmode
\begin{enumerate}
\item After $\PP$, the bound in Theorem~\ref{main}(2) persists
in any further extension containing no Cohen real over $V$.
It fails after adding a Cohen real over $V[\mathcal G]$.
\item After $\QQ$, both conclusions of Theorem~\ref{second}
persist under any further $\sigma$-centered forcing, in particular
under Cohen forcing.
\end{enumerate}
\end{prop}
\begin{proof}
For (1), let $\mathcal G$ be $\PP$-generic, put $F=F_{p_{\mathcal G}}$,
and let $W$ be any further extension of $V[\mathcal G]$.
Suppose there is no $c\in(2^\omega)^W$ that is Cohen over $V$.
Then for each $u\in(2^\omega)^W$ there is a set
$J\subseteq 2^{<\omega}$, $J\in V$, such that
$\bigcup_{s\in J}[s]$ is dense open and
$u\notin\bigcup_{s\in J}[s]$. The complement of this union is
$[\mathcal T]$ for a tree $\mathcal T\in V$ with nowhere dense body. Lemma~\ref{fusion} gives
$F(u)\le 2\max(\id,h_{\mathcal T})+1\in V$. For every $g\in\omega^\omega\cap V$ and $N<\omega$, the set
$O_{g,N}$ defined in the proof of Corollary~\ref{cor:miller-compact}
is dense open in $V[\mathcal G]$. If $c$ is Cohen over
$V[\mathcal G]$, then $c\in O_{g,N}$ for every such $g$ and $N$.
Hence $F(c)\not\ls g$ for every $g\in\omega^\omega\cap V$.

For (2), let $W_1$ be the $\QQ$-extension of $V$. The argument for
\eqref{dominates} is absolute for the witnesses already chosen
in $W_1$. For \eqref{slow}, we need only that each new choice
from a sequence of nonempty finite sets in $W_1$ agrees infinitely
often with an old choice. This is the observation that $\sigma$-centered
forcing adds no bounded eventually different reals
\cite[author version, p.~8]{BrendleLoewe}. For completeness,
below a condition forcing
$\dot t\in\prod_i E_i$, with $(E_i)_{i<\omega}\in W_1$,
write the order as $\bigcup_j C_j$ with each $C_j$ centered, so every
finite subset of $C_j$ has a common extension. In $W_1$, partition
$\omega$ into pairwise disjoint infinite sets $(I_j)_{j<\omega}$.
For each $j<\omega$ and $i\in I_j$ choose $r_i\in E_i$ so that
$(\forall p\in C_j)(\exists p'\le p)\ p'\Vdash\dot t(i)=r_i$.
If this were impossible, for each $r\in E_i$ there would be
$p_r\in C_j$ with $p_r\Vdash\dot t(i)\ne r$.
Since $C_j$ is centered and $E_i$ is finite, there would be
$q$ with $q\le p_r$ for every $r\in E_i$. Then
$q\Vdash\dot t(i)\in E_i$, $q\Vdash(\forall r\in E_i)\ \dot t(i)\ne r$,
a contradiction. For any condition $p$ of the restricted
order choose $j$ with $p\in C_j$. Given $N<\omega$, there are
$i\in I_j$ with $i\ge N$ and $p'\le p$ such that
$p'\Vdash\dot t(i)=r_i$. Thus, by density, the condition from
which we started forces
$\sup\{i\in\omega:\dot t(i)=r_i\}=\omega$
for the sequence $(r_i)_{i<\omega}\in W_1$. Cohen forcing is countable, hence $\sigma$-centered.
\end{proof}

\paragraph{Further questions.}
The proof uses a dominating scale and a stage of cofinality $\omega_1$
at which the witnesses can be read. Can the nonexistence of Michael
spaces be consistent with $\bb<\dd$? Can it hold with
$\bb=\dd=\cc>\aleph_2$?

\paragraph{Formalization.}
The \href{https://github.com/mezabarbarm/michael-problem/tree/395c74e6348fc0a8272d08753695e832778cb04d/lean}{Lean code on GitHub}
formalizes an earlier proof of Theorem~\ref{headline} and
Corollary~\ref{independence}. For the second forcing it uses an ultrafilter
constructed under $\mathsf{CH}$. In Section~\ref{secondposet}
we use the ideal $\mathcal I$ defined in $\mathsf{ZFC}$.

\paragraph{Acknowledgments.}
We thank Vinícius de Oliveira Rodrigues for helpful discussions in
the early stages of this work and for his encouragement. We are grateful to
Boaz Tsaban for encouraging conversations and for suggesting
the applications to Menger spaces and related selection principles
discussed in Section~\ref{sec:selection}.

\Needspace{10\baselineskip}
\paragraph{Declaration of AI assistance.}
Over several weeks we used OpenAI Codex with GPT-6 Astra and
GPT-6.2 Astra, together with Anthropic's Claude Fable, to explore
Michael's problem. We then supplied the partial results
to GPT-6.3 Astra, which produced the proof of independence
after about twelve hours. We also used AI tools to search the
literature, draft portions of the manuscript and critically review
the arguments.
In rewriting the arguments and simplifying the proof, we tried to
trace the ideas back to their sources and give due credit to the
many mathematicians whose work made this result possible.
We take full responsibility for the contents of this paper.

\Needspace{9\baselineskip}

\end{document}